\documentclass[11pt,a4paper,leqno]{amsart}
\usepackage[T1]{fontenc}
\usepackage{lmodern}
\usepackage{amsmath,amssymb,amsthm}
\usepackage[textwidth=148mm,textheight=235.8mm,centering,headsep=7mm]{geometry}
\usepackage{microtype}
\DeclareMicrotypeSet[expansion]{bodytext}{encoding=T1,family={rm*,sf*},size={normalsize,footnotesize,large}}
\UseMicrotypeSet[expansion]{bodytext}
\usepackage[hidelinks]{hyperref}
\hypersetup{pdftitle={The invariant subspace problem for positive operators on l2},
 pdfauthor={Daniel Kmita and Carlos Lizama},pdflang={en},
 pdfkeywords={invariant subspace, positive operator, matrix polynomial, Banach lattice}}
\numberwithin{equation}{section}
\newtheorem{principal}{Theorem}

\newtheorem{theorem}{Theorem}[section]
\newtheorem{lemma}[theorem]{Lemma}
\newtheorem{corollary}[theorem]{Corollary}
\newtheorem{proposition}[theorem]{Proposition}
\theoremstyle{definition}
\newtheorem{definition}[theorem]{Definition}

\newcommand{\N}{\mathbb{N}}
\newcommand{\C}{\mathbb{C}}
\newcommand{\R}{\mathbb{R}}
\newcommand{\one}{\mathbf{1}}
\newcommand{\norm}[1]{\lVert#1\rVert}
\newcommand{\ip}[2]{\langle #1,#2\rangle}
\newcommand{\JJ}{\mathcal J}
\newcommand{\TT}{\mathcal T}
\newcommand{\Acal}{\mathcal A}
\newcommand{\KK}{\mathcal K}
\newcommand{\re}{\operatorname{Re}}

\DeclareMathOperator{\err}{err}
\newcommand{\sone}{\mathcal S_1}
\DeclareMathOperator{\dist}{dist}
\DeclareMathOperator{\diag}{diag}
\DeclareMathOperator{\ran}{ran}
\DeclareMathOperator{\Lat}{Lat}
\DeclareMathOperator{\Tr}{tr}
\newcommand{\doi}[1]{\href{https://doi.org/#1}{\nolinkurl{doi:#1}}}
\newcommand{\hx}[1]{\href{https://hexagonmath.org/#1}{Hexagon \texttt{#1}}}
\allowdisplaybreaks[1]
\title[Positive operators on $\ell^2$]{The invariant subspace problem for positive operators on $\ell^2$}
\author{Daniel Kmita}
\address{Departamento de Matem\'atica, Universidade Federal de Santa Catarina, Florian\'opolis, Brazil}
\email{danieljkm77@gmail.com}
\author{Carlos Lizama}
\address{Departamento de Matem\'atica y Ciencia de la Computaci\'on, Universidad de Santiago de Chile, Santiago, Chile}
\email{carlos.lizama@usach.cl}
\thanks{Daniel Kmita was supported in part by the Coordena\c{c}\~ao de Aperfei\c{c}oamento de Pessoal de N\'ivel Superior -- Brasil (CAPES) -- Finance Code 001. Carlos Lizama was supported by ANID, Chile, through FONDECYT grant 1260057.}

\begin{document}
\begin{abstract}
We construct a contraction on complex $\ell^2$ whose matrix in the
standard basis has strictly positive entries and whose only closed
invariant subspaces are zero and the whole space. This answers the
question of Abramovich, Aliprantis and Burkinshaw about positive
operators on $\ell^p$ for $p=2$. The spectrum is $[0,1]$ and is
entirely continuous. For every integer $m\ge1$, the diagonal entries
of the $m$th power sum to one.

A finite Markov chain creates two copies of the orthogonal complement
of a fixed vector while preserving each original coordinate. By
controlling matrix polynomials along a path of finite matrices, we
also prescribe a strong-star limit and the limiting norms of
polynomials in the operator and its adjoint. For irreducible
nonnegative matrices of spectral radius one, we obtain a sharp
finite trace criterion for approximation by coordinate compressions.
\end{abstract}
\maketitle

\section{Introduction}\label{sec:intro}
A bounded linear operator on complex $\ell^2$ is \emph{positive in the
coordinate order} if its matrix in the standard basis has nonnegative
entries. Equivalently, it maps nonnegative sequences to nonnegative
sequences. We use the same definition on $\ell^p$ for $1\le p<\infty$.

In finite dimensions the Perron--Frobenius theorem gives a nonnegative
eigenvector, hence an invariant line. In 1998 Abramovich, Aliprantis
and Burkinshaw \cite[\S16, Problem~5.2, p.~73]{aab} asked whether
every positive operator on $\ell^p$, $1\le p<\infty$, has a nonzero
proper closed invariant subspace. See also Emel'yanov
\cite[Open question~13, p.~20]{emelyanov}.

For $p=2$ the answer is negative. In fact, every entry of our matrix
is strictly positive and its spectral radius equals its norm.

Write $(e_j)_{j\ge1}$ for the standard basis of $\ell^2$,
$\Lat(T)$ for the family of closed complex subspaces $M$ with
$TM\subseteq M$, and $\sigma(T)$ for the spectrum of $T$. A
\emph{contraction} has norm at most one. A point $\lambda$ is in
the \emph{continuous spectrum} if $\lambda I-T$ is injective with
dense proper range. Inner products are linear in the first variable.

\begin{principal}\label{main}
There is a contraction $T$ on $\ell^2$ such that
\[
 \ip{Te_j}{e_i}>0\quad(i,j\ge1),\qquad
 \Lat(T)=\{\{0\},\ell^2\},\qquad \sigma(T)=[0,1].
\]
The whole spectrum is continuous. For every integer $m\ge1$,
\begin{equation}\label{diagidentity}
 \sum_{j=1}^\infty\ip{T^me_j}{e_j}=1.
\end{equation}
\end{principal}

The closed span of $x,Tx,T^2x,\ldots$ is the smallest closed
invariant subspace containing $x$. Thus the assertion about
$\Lat(T)$ means that every $x\ne0$ is \emph{cyclic}, that is,
this span is all of $\ell^2$.

The same matrix works over the reals. A closed real invariant
subspace $M$ gives a closed complex invariant subspace $M+iM$
with real part $M$.

It is easy to see what strict positivity rules out. No nonempty
proper subset of the standard basis can have invariant closed span,
since each $Te_j$ has full support. What about other subspaces?
For a unit vector $u$ with strictly positive coordinates, the
orthogonal projection $P_u x=\ip{x}{u}u$ has strictly positive
entries, yet it vanishes on the entire hyperplane $u^\perp$.
See \cite[\S\S3--4]{ggt} for related results.

\subsection{Why the order matters}
Tradacete \cite[Theorem~1.1]{trad}
recently constructed a positive contraction on $L^2[0,1]$, with
Lebesgue measure and the usual order, for which every nonzero
vector is cyclic. Since $L^2[0,1]$ and $\ell^2$ are unitarily
isomorphic, one might hope to answer the question on sequences by choosing
an orthonormal basis in which his operator has nonnegative entries.

The obstruction is spectral. Tradacete's operator is
\emph{quasinilpotent}, that is, its spectral radius is zero.
To see why this is impossible here, let $B$ be positive on $\ell^2$
and suppose that every nonzero vector is cyclic. Fix $j$. If $Be_j=0$,
the line $\C e_j$ is invariant. Hence $Be_j$ is nonzero and cyclic,
so its iterates cannot all have zero $j$th coordinate. Thus for some $m\ge1$ we have
$a=\ip{B^me_j}{e_j}>0$. Positivity gives
\[
 B^me_j\ge a e_j,\qquad B^{km}e_j\ge a^k e_j\quad(k\ge1).
\]
Taking norms and using the spectral radius formula gives
$r(B)\ge a^{1/m}>0$.
Since similarity preserves both
the spectral radius and the cyclicity of every nonzero vector,
even a change of basis by a bounded invertible operator cannot work.

This is the cycle argument of Abramovich, Aliprantis and
Burkinshaw \cite{cyclesgraph}, also recalled in \cite[p.~2]{trad}.
More generally, a positive operator $B$ on $\ell^p$ has a nontrivial
closed invariant subspace as soon as $\norm{B^nx}^{1/n}\to0$ for
one nonzero $x\ge0$ \cite{cycles}, \cite[Corollary~5.5]{aab}.

Operators as in Theorem~\ref{main} are exceptional. Among positive contractions on
$\ell^2$, those with a nontrivial closed invariant subspace form
a comeagre set \cite[Theorem~4.2]{gillet}, both for pointwise norm
convergence of the operators (strong topology) and of the operators
and their adjoints (strong-star topology).

\subsection{What becomes of the fixed vector?}
At each finite stage we construct a path of matrices $F_n(s)$,
$0\le s\le1$. Its endpoint $B_n=F_n(1)$ has a simple eigenvalue
$1$ and all its other eigenvalues are zero.
Let $u_n$ be its positive fixed unit vector. Extending $B_n$ by
zero, we arrange that $B_n$ and $B_n^*$ converge strongly to $T$
and $T^*$. If $u_n$ tends weakly to $u$ along a subsequence, then
along that subsequence
\[
 \ip{u}{y}=\lim_n\ip{u_n}{B_n^*y}=\ip{u}{T^*y}\quad(y\in\ell^2).
\]
Thus $Tu=u$. If $T$ has the properties in Theorem~\ref{main},
this forces $u=0$, so weak compactness gives $u_n\rightharpoonup0$.
In the construction we enforce this convergence directly by
\eqref{incl}, before proving cyclicity (Section~\ref{sec:limit}).

Weak convergence alone is easy to arrange. For
$u_n=(e_1+\cdots+e_n)/\sqrt n$ we have $u_n\rightharpoonup0$,
but $P_{u_n}$ tends strongly to zero as well. Each projection
has diagonal sum one, and none of that sum survives.

Our matrices have trace one in every positive integer power.
We change their action on the old coordinates so little at each
step that the diagonal sums persist in the limit
(Section~\ref{sec:cyclic}). These sums refer to the standard basis.
No positive integer power of $T$ is compact, since its spectrum
is $[0,1]$.

What do we gain from $u_n\rightharpoonup0$? Let $H_n$ be the
coordinate space of $B_n$, with orthogonal projection $P_n$.
As these spaces exhaust the coordinates, $P_nx\to x$.
The projections onto $H_n\ominus\C u_n$ therefore satisfy
$P_nx-\ip{x}{u_n}u_n\to x$.
Thus we can approximate any pair of vectors in the very spaces
on which our matrices are nilpotent.

\subsection{Keeping the coordinates}\label{sec:coordinates}
Enflo \cite{enflo} and Read \cite{read,readone} constructed
operators without nontrivial closed invariant subspaces on Banach
spaces, including $\ell^1$ in \cite{readone}. Our starting point
is the coupled-block construction on Hilbert space in the preprint
of Claude (Anthropic) \cite{coupled}, subsequently developed by
Badea \cite{badea,badeaq} and Tradacete \cite{trad}.

To make every nonzero vector cyclic we must separate each pair of
nonzero vectors $x,y$ by a polynomial $q$ with $\ip{q(T)x}{y}\ne0$.
Indeed, a failure of cyclicity gives a nonzero $y$ orthogonal to
the orbit of $x$. The separation argument of \cite[\S5]{coupled}
and \cite[\S4]{trad} calls for one polynomial to approximate two
prescribed polynomials acting on separate copies of a space.
We adapt Tradacete's interpolation method \cite[Lemma~2.1 and
Proposition~2.2]{trad}.

In Tradacete's construction the two copies arise naturally.
Bisect an interval and write its indicator as the sum of the
indicators of the two halves. In $\ell^2$ a coordinate vector
cannot be split in this way. Indeed $0\le x\le e_j$ implies that
$x$ is a multiple of $e_j$. We keep each coordinate intact and
make the two copies on the orthogonal complement of the fixed vector.

Here is the elementary identity that makes this possible. Let $A$
be a finite nonnegative matrix with $Au=A^*u=u$ for a strictly
positive unit vector $u$. Write $A=P_u+N$, so $Nu=N^*u=0$.
Although $N$ may have entries of either sign, for any two matrices
$D,R$ of the same size with $0\le R\le D$ entry by entry we have
\[
 P_u\otimes D+N\otimes R
       =P_u\otimes(D-R)+A\otimes R .
\]
The right side has nonnegative entries. On the left, the first
term vanishes on all vectors $x\otimes v$ with $x\perp u$.
If $R$ has two orthogonal unit eigenvectors $e,a$ for the same
eigenvalue $c$ close to one, the maps
\[
 x\longmapsto x\otimes(e+a)/\sqrt2,\qquad
 x\longmapsto x\otimes(e-a)/\sqrt2
 \quad (x\perp u)
\]
give two orthogonal invariant copies of $cN|_{u^\perp}$, since
$N$ preserves $u^\perp$. Their normalized
sum is $x\mapsto x\otimes e$. Thus if $e$ is a coordinate vector,
this is the original coordinate inclusion on $u^\perp$.

It remains to arrange that $D$ almost fixes $e$ although its fixed
unit vector has very small inner product with $e$. Consider the
Markov chain on binary words of length $L$ which deletes the first
letter and appends an independent letter, zero with probability
$p$. Let $e$ be the normalized indicator of the all-zero word in
the space of square-integrable functions for the stationary product
measure. Starting at this word, the probability of being there at
time $k\le L$ is $p^k$, whereas its stationary probability is $p^L$.

For the transition operator $S$ and the constant unit vector $v$ this gives
\[
 \ip{S^ke}{e}=p^k\quad (1\le k\le L),\qquad Sv=v,\qquad \ip{e}{v}=p^{L/2}.
\]
Since $S$ is a contraction, $\norm{S^ke-e}^2\le2(1-p^k)$, and the
same holds for the adjoint. We first choose $p<1$ close to one
for the finite range of times we need. We can then make the inner
product with $v$ arbitrarily small by taking $L$ large.

For the second direction, set the row and column of $e$ in $S$
equal to zero. The resulting matrix $C$ has a nonnegative unit
eigenvector $a\perp e$ with eigenvalue close to one for large $L$.
But $Ce=0$. Let $D$ be an average of positive powers of $S$.
To form $R$ we rescale the same average of powers of $C$ and
restore one diagonal entry at $e$. Why is there room for it?
The diagonal entry of $D$ at $e$ is close to one, while that
of the second average is zero. Thus we can arrange $0\le R\le D$, $Dv=v$ and
$Re=ce$, $Ra=ca$ for the same $c$ close to one in all the averages
(Section~\ref{sec:markov}). The enlarged
matrix fixes $u\otimes v$, whose projection onto the original
coordinates has norm $p^{L/2}$.

The two copies need not reduce the matrix. A nearby left
eigenvector gives a similarity close to the identity that puts the
matrix in block diagonal form. We can then perturb the two blocks
separately before joining them (Sections~\ref{sec:copies}
and~\ref{sec:couple}).

\subsection{What does the limit determine?}
The polynomials separating pairs of vectors may have very high
degree. To control their norms at all later stages we join each
matrix to zero by a path and estimate the polynomials along it.

Let $\TT$ denote the class of operators satisfying all the
conclusions of Theorem~\ref{main}, including \eqref{diagidentity}.
Suppose that a sequence in $\TT$ converges strongly together with
its adjoints. How much does the limit tell us about the norms of
polynomials in the operators and their adjoints? We shall see that
the strong-star limit can record just the endpoint of a path,
while the limiting norms depend on the entire path.

We call a continuous
path $F:[0,1]\to M_h(\R)$ of real matrices acting on $\C^h$
\emph{admissible} if it satisfies the following conditions.
\begin{enumerate}
\item $F(0)=0$ and every matrix entry is nondecreasing in $s$.
\item There are a real unit vector $u$ with strictly positive
coordinates and a real function $\alpha$ with $\alpha(1)=1$ such
that $F(s)u=F(s)^*u=\alpha(s)u$ for every $s$.
\item In a single real orthonormal basis of $u^\perp$, all the
restrictions $F(s)|_{u^\perp}$ are strictly lower triangular.
\end{enumerate}
For instance, $s\mapsto sP_u$ is admissible for every such $u$.

To state the result we allow matrix coefficients. A \emph{matrix $*$-polynomial} is a finite sum $Q=\sum_w Q_w w$
over words $w$ in two letters $z,z^*$, with coefficients
$Q_w\in M_r(\C)$ of a common size $r\ge1$. Its degree is the
maximum length of a word with nonzero coefficient. We include zero
among polynomials of degree at most $D$. For an operator $A$ on a
Hilbert space $H$, put
\[
 Q(A)=\sum_w Q_w\otimes w(A,A^*)\quad\text{on }\C^r\otimes H,
 \qquad \nu(Q)=\sum_w\norm{Q_w}.
\]
The empty word acts as the identity $I_H$. We call a polynomial
in $z$ alone \emph{analytic}. For a continuous matrix path $G$ on
$[0,1]$ write $M_G(Q)=\max_{0\le s\le1}\norm{Q(G(s))}$.

\begin{principal}[Realization of a matrix path]\label{path}
For every admissible path $F$ on $\C^h$ there is a sequence
$(T_k)$ in $\TT$ such that
\[
 T_k\longrightarrow F(1)\oplus0\quad\text{in the strong-star topology},
\]
where $\C^h$ occupies the first $h$ coordinates of $\ell^2$.
For every fixed integer $D\ge0$,
\begin{equation}\label{control}
 \lim_{k\to\infty}\ \sup_{\substack{\deg Q\le D\\ \nu(Q)\le1}}
 \left|\,\norm{Q(T_k)}-M_F(Q)\,\right|=0 ,
\end{equation}
with the supremum taken over matrix $*$-polynomials of all sizes.
\end{principal}

The same sequence works for every fixed degree bound. Norm
convergence to $F(1)\oplus0$ is impossible, since $p(z)=z^h(1-z)$
annihilates this operator but $\norm{p(T_k)}\ge p(1/2)>0$.

Here is a simple instance of the distinction between a path and its
endpoint. Put $u=(1,1,1)/\sqrt3$ and let $P=P_u\oplus0$ average
the first three coordinates and annihilate the rest. Choose a real
orthonormal basis $a,b$ of $u^\perp$ in $\C^3$. For $0\le t\le1$
join zero to $P_u$ by the path
\[
 F_t(s)u=su,\qquad F_t(s)a=(t/3)\min(s,1-s)b,\qquad
 F_t(s)b=0,\qquad 0\le s\le1 .
\]
These paths are admissible, as we verify in
Section~\ref{sec:profiles}. On $u^\perp$, $F_t(s)-F_t(s)^*$ is
a quarter-turn multiplied by $(t/3)\min(s,1-s)$, with maximum
norm $t/6$. Thus for each $t$
Theorem~\ref{path} gives a sequence $(T_{k,t})$ in $\TT$ such that
\[
 T_{k,t}x\longrightarrow Px,\quad T_{k,t}^*x\longrightarrow Px
 \quad(x\in\ell^2),\qquad
 \lim_{k\to\infty}\norm{T_{k,t}-T_{k,t}^*}=t/6 .
\]
Thus the difference tends to zero on each fixed vector, while
the limit of its norms depends on $t$.

For these sequences, deleting any finite set of rows and the
corresponding columns of the difference preserves its norm for
every $k$. Yet the first three diagonal entries of $T_{k,t}^m$
account in the limit for the entire sum in \eqref{diagidentity}
for every fixed $m\ge1$ (Corollary~\ref{profiles}).

The condition $T_k\in\TT$ in Theorem~\ref{path} matters. By combining
\cite[Lemma~2.1]{skou} and \cite[Theorem~A(a)]{badeaq} one can
obtain both limits with quasinilpotent counterexamples, which
cannot be positive in the coordinate order. We give the comparison
after the proof of Theorem~\ref{path}.

\subsection{Which matrices can occur?}
Can we recognize a possible endpoint without first finding a path
to it? In the case considered below, finitely many traces suffice. Let $J_h:\C^h\to\ell^2$ be the inclusion into the
first $h$ coordinates and $\Tr$ the finite-dimensional trace.
A nonnegative matrix $B=(b_{ij})$ is \emph{irreducible} if,
in the graph with arrows $j\to i$ when $b_{ij}>0$, every vertex
can be reached from every other vertex.

\begin{corollary}[Finite coordinate limits]\label{endpoints}
Let $B$ be an irreducible nonnegative $h\times h$ matrix with
$h\ge2$ and $r(B)=1$. The following are equivalent.
\begin{enumerate}
\item $J_h^*T_nJ_h\to B$ in norm for some sequence $(T_n)$ in $\TT$.
\item $\norm B\le1$ and $\Tr(B^m)\le1$ for $1\le m\le 2(h-1)$.
\item $B^{h-1}=P_u$ for a real unit vector $u$ with strictly positive
coordinates.
\item Some sequence in $\TT$ converges to $B\oplus0$ in the
strong-star topology.
\end{enumerate}
For every $h\ge2$, testing only the first $2(h-1)-1$ powers in
\textup{(ii)} is insufficient, even for matrices with strictly
positive entries.
\end{corollary}

A diagonal entry of a power is the sum of the weights of walks
returning to their starting point, each walk contributing the
product of its matrix entries. Passing to a corner retains only the walks inside
it, so positivity and \eqref{diagidentity} give the trace bounds.
Once (iii) holds we can take the straight path $s\mapsto sB$.
Thus a condition on one finite corner suffices for (iv), although
the sequences in (i) and (iv) may differ. For $h=1$ and $r(B)=1$,
the only nonnegative matrix is $[1]$.

\subsection{From one finite matrix to the next}
In Proposition~\ref{step} the new endpoint must almost agree
with the old endpoint on the old coordinates. Where, then, can
it reproduce the rest of the path?

For each point of the old path, a copy of the entire old space
on new coordinates recovers the matrix and its adjoint up to a
small error. These copies of the whole space serve a different purpose from
the two copies of the orthogonal complement used for interpolation.
They give the lower bound in \eqref{control}.
For the upper bound we apply the identity of
Section~\ref{sec:coordinates} to each increment $\gamma P_u+N$,
replacing $P_u$ by $\gamma P_u$. Logarithmic averages of powers of
the transitions give weights corresponding approximately to one
point of the path. To treat mixed products we first approximate
the adjoint averages by analytic polynomials in the same transition.
Only then do we use unitary dilation to bound the whole polynomial
(Lemma~\ref{lem:path-transfer}).
The order of these steps matters. Compressing a unitary dilation
recovers the powers of a contraction, but in general it fails to
recover products involving the contraction and its adjoint.

This still leaves the issue of cyclicity. A dense set of cyclic
vectors would not suffice. More accurate approximations of $x,y$
may yield ever smaller separations. In Lemma~\ref{lem:words}
we fix a lower bound at one stage. The polynomials change at
later stages, but a fixed fraction of that bound survives.

Sections~\ref{sec:markov}--\ref{sec:couple} prove
Proposition~\ref{step}. Sections~\ref{sec:limit} and~\ref{sec:cyclic}
pass to the limit and establish Theorem~\ref{main}.
Section~\ref{sec:models} proves Theorem~\ref{path} and
Corollary~\ref{endpoints} and returns to the three-coordinate
example. The final sections study polynomial bounds as the degree
grows and further properties of the limiting operators.

\section{The finite extension proposition}\label{sec:step}
\subsection{Stages and polynomial families}
We write $\N=\{1,2,\ldots\}$. Finite spaces carry a specified orthonormal basis. A coordinate
inclusion takes each vector of one such basis to a distinct vector
of the other. Positivity always refers to these bases. We will also
use orthogonal changes of basis for triangularization.

Let $F$ be an admissible path on a finite coordinate space $H$ with
vector $u$ as in the introduction. Put $E=u^\perp$ and $d=\dim E$.
Then $E$ is invariant for $F(s)$ and its adjoint. Write
\begin{equation}\label{stage}
 F(s)=\alpha(s)P_u+t(s),\qquad
 \alpha(s)=\ip{F(s)u}{u},\qquad t(s)u=t(s)^*u=0 .
\end{equation}
We use $t(s)$ both for the restriction to $E$ and for its extension
by zero on $\C u$. In operator expressions we abbreviate $F(1)$
and $t(1)$ to $F$ and $t$. In the triple $(H,u,F)$ and in
subscripts such as $M_F$, the letter $F$ denotes the entire path.

\begin{definition}\label{def:stage}
A \emph{stage} is a triple $(H,u,F)$ as above such that $d\ge1$,
the path is piecewise affine and all entries of $F(1)$ are strictly
positive. We further require that each entry on the first subdiagonal
of $t(1)|_E$ in the common triangular basis be nonzero.
For $d=1$ this last requirement is vacuous.
\end{definition}

The scalar $\alpha(s)$ is continuous and nondecreasing from zero to one.
Every admissible path consists of contractions. In fact, if $B$ is
entrywise nonnegative and $Bu=B^*u=\lambda u$ with $u_i>0$ and
$\norm u=1$, then
\begin{equation}\label{schur}
 \sum_i |(Bx)_i|^2
 \le \sum_i (Bu)_i\sum_j B_{ij}\frac{|x_j|^2}{u_j}
 =\lambda\sum_j (B^*u)_j\frac{|x_j|^2}{u_j}
 =\lambda^2\norm{x}^2 .
\end{equation}
The first inequality is Cauchy--Schwarz in row $i$ with weights
$B_{ij}u_j$, applied to the numbers $x_j/u_j$. It also holds when
$\lambda=0$. Testing on $u$ gives $\norm B=\lambda$.
Applied to $F(s)$ and to each increment $F(s)-F(r)$ for
$r\le s$, this gives norms $\alpha(s)$ and $\alpha(s)-\alpha(r)$.

Two different polynomial families enter the argument. We use scalar
polynomials to separate vectors inside a stage. For this purpose put
\begin{align*}
 \JJ_F&=\{p\in z^2\C[z]:\deg p<d,\ 
               \max_{0\le s\le1}\norm{p(t(s))|_E}\le1\},\\
 \Acal_F&=\{p(t)|_E:p\in\JJ_F\}.
\end{align*}
For $d=1,2$ both families consist only of zero. In a strictly lower
triangular $d\times d$ matrix, the only way to go from column $1$
to row $d$ in $d-1$ steps is to advance by one at every step. Thus
the bottom left entry of the $(d-1)$st power is the product of the
first subdiagonal entries, interpreted as one for $d=1$.
It follows that $t|_E$ has minimal polynomial $z^d$. Evaluation at $t|_E$ is
injective on polynomials of degree less than $d$, with bounded inverse
on its image by finite dimensionality. The endpoint bound therefore
bounds all coefficients in $\JJ_F$. The path constraints are closed.
It follows that $\JJ_F$ is compact in coefficient space and $\Acal_F$
is compact in operator norm. We will see in Section~\ref{sec:couple}
why divisibility by $z^2$ is useful.

For norm estimates we allow matrix $*$-polynomials, as defined
before Theorem~\ref{path}. We call a family $\KK$ of such polynomials
\emph{bounded} if the degrees and coefficient sums are uniformly
bounded. The matrix size may vary. We adjoin zero to each such family. For $R\ge1$ define
\[
 C_R(\KK)=1+\sup_{q\in\KK}
       \sum_{|w|\ge1}|w|\,\norm{q_w}R^{|w|-1}.
\]
For scalar analytic $q$ this uses $|[z^j]q|$ in degree $j$, where
$[z^j]q$ denotes the coefficient of $z^j$.
If $A,B$ act on two Hilbert spaces and $V$ maps the first space to
the second, put
\[
 \err(B,A;V)=\max\{\norm{BV-VA},\norm{B^*V-VA^*}\}.
\]
For $\max(\norm A,\norm B)\le R$ and a polynomial $q\in\KK$ with
coefficient size $r$ we have
\begin{equation}\label{lip}
 \norm{q(B)(I_r\otimes V)-(I_r\otimes V)q(A)}
 \le C_R(\KK)\err(B,A;V).
\end{equation}
Indeed, moving $V$ through a nonempty word $w$ gives $|w|$ terms.
Each contains $BV-VA$ or $B^*V-VA^*$ and $|w|-1$ factors of norm
at most $R$. Tensoring with $q_w$ multiplies the resulting bound
$R^{|w|-1}\err(B,A;V)$ by $\norm{q_w}$, independently of $r$.
Sum over the words, noting that the empty word contributes zero.
For analytic polynomials only the first error is needed. When
$V=I$ we can use $\norm{B-A}$.

\subsection{What must survive an extension}
We mark the data of the new stage with a hat.
The coordinate inclusion $\iota$ in (i) keeps each old basis vector
as a coordinate of the new space. The isometries $J_-,J_+$ in (ii)
let us preserve independent polynomial choices on two copies of $E$.
Part (iii) separates new pairs of vectors. Finally, the isometries
$V_s$ in (iv) recover the entire old path on new coordinates.

\begin{proposition}[Finite extension]\label{step}
Let $(H,u,F)$ be a stage, $\delta>0$ and $\KK$ a bounded family of
matrix $*$-polynomials. There exist a stage $(\widehat H,\widehat u,\widehat F)$, a
coordinate inclusion $\iota:H\to \widehat H$ and isometries
$J_-,J_+:E\to \widehat E=(\widehat u)^\perp$ with orthogonal ranges such that
the following assertions hold.
\begin{enumerate}
\item The inclusion satisfies
\begin{align}
 \err(\widehat F(1),F(1);\iota)&<\delta,\qquad \norm{\iota^*\widehat u}<\delta, \label{incl}\\
 \left\|\iota|_E-\frac{J_-+J_+}{\sqrt2}\right\|&<\delta . \label{inclbis}
\end{align}
Moreover,
\begin{equation}\label{old}
 M_{\widehat F}(q)\le M_F(q)+\delta\qquad(q\in\KK).
\end{equation}
\item For every $A_-,A_+\in\Acal_F$ there is $B\in\Acal_{\widehat F}$ with
\begin{equation}\label{lift}
 \norm{B-J_-A_-J_-^*-J_+A_+J_+^*}<\delta .
\end{equation}
\item There is $\mu>0$ such that for $x,y\in \widehat E$ satisfying
\[
 \max(\norm x,\norm y)\le2,\qquad
 \min(\norm{J_-^*x},\norm{J_+^*y})\ge1/4
\]
some $B\in\Acal_{\widehat F}$ satisfies $\re\ip{Bx}{y}\ge\mu$.
\item For every $s\in[0,1]$ there is an isometry
$V_s:H\to \widehat H\ominus\iota H$ satisfying
\begin{equation}\label{recover}
 \err(\widehat F(1),F(s);V_s)<\delta .
\end{equation}
\end{enumerate}
\end{proposition}

For example, applying \eqref{lip} to $V_s$, using its isometry
property and then maximizing over $s$ gives
\[
 M_F(q)-C_1(\KK)\delta\le \norm{q(\widehat F(1))}
 \le M_{\widehat F}(q)\le M_F(q)+\delta\quad(q\in\KK).
\]
The ranges of the $V_s$ need not be mutually orthogonal. The constant $\mu$ may
become arbitrarily small from one stage to the next. We choose
the tolerances of all subsequent extensions only after it is known.

\section{Polynomial bounds and a finite Markov chain}\label{sec:markov}

We first address the bound \eqref{old}. Suppose we replace each
increment of a matrix path by its tensor product with an average of
powers of a contraction. In general the polynomial bounds of the path
can change. We choose the averages so that, after substituting a scalar
in the unit disc for the contraction, the new path stays close to the
old one. The matrix form of von Neumann's inequality then gives a bound
independent of the space on which the contraction acts. We will use
this fact twice, for a Markov chain and for the same chain killed
upon visiting a distinguished state.

\subsection{Logarithmic averages}

Fix a partition $0=s_0<\cdots<s_\ell=1$. For $1\le j\le\ell$, let
$\theta_j$ vanish on $[0,s_{j-1}]$, equal one on $[s_j,1]$, and be
affine on $[s_{j-1},s_j]$. Write
$\theta(s)=(\theta_1(s),\ldots,\theta_\ell(s))$. A continuous path
affine on this partition is the sum of its initial value and its
successive increments weighted by the $\theta_j(s)$.

For an integer $D\ge2$, put
\[
 H_D=\sum_{k=1}^D\frac1k,\qquad
 f_D(z)=\frac1{H_D}\sum_{k=1}^D\frac{z^k}{k}.
\]
The coefficients are nonnegative, $f_D(0)=0$ and $f_D(1)=1$.
In particular, $|f_D(z)|\le1$ for $|z|\le1$. The unnormalized sum
$H_Df_D$ evaluated on a nilpotent Jordan block of size $D+1$ occurs,
for example, in the proof of \cite[Lemma~2.1]{skou}. Here we choose
several degrees so that all the averages select the same point on
a piecewise affine path, up to a prescribed error.

\begin{lemma}\label{ramps}
For each $\eta>0$ there exist integers $2\le D_1<\cdots<D_\ell$
such that for every $|z|\le1$ and $s\in[0,1]$ one can find a single
$r\in[0,1]$ satisfying
\[
 \max_{1\le j\le\ell}
    |\theta_j(s) f_{D_j}(z)-\theta_j(r)|<\eta .
\]
\end{lemma}

\begin{proof}
For $z\ne1$ let $b(z)=\max\{0,\log(1/|1-z|)\}$, and set
$b(1)=+\infty$. We claim that uniformly on the closed unit disc,
\begin{equation}\label{harmonic}
 f_D(z)=\min\{1,b(z)/\log D\}+O(1/\log D).
\end{equation}
The identity at $z=1$ is exact. For $z\ne1$ put
$K=\min\{D,\lfloor1/|1-z|\rfloor\}$ and use the convention $H_0=0$.
Since $|1-z^k|\le k|1-z|$,
\[
 \left|\sum_{k=1}^{K}\frac{z^k}{k}-H_K\right|
 \le K|1-z|\le1.
\]
If $K<D$, the sums $Z_j=\sum_{k=K+1}^{j}z^k$ satisfy
$|Z_j|\le 2/|1-z|$. Summation by parts gives
\[
 \left|\frac{Z_D}{D}
 +\sum_{j=K+1}^{D-1}Z_j\left(\frac1j-\frac1{j+1}\right)\right|
 =\left|\sum_{k=K+1}^{D}\frac{z^k}{k}\right|
 \le\frac{2}{(K+1)|1-z|}\le2 .
\]
This also covers $K=0$. The integral comparison for harmonic sums
gives $H_K=\log(\max\{1,K\})+O(1)$. Taking the integer part changes
the logarithm of a number at least one by at most $\log 2$. Hence
$H_K=\min\{\log D,b(z)\}+O(1)$, and division by
$H_D=\log D+O(1)$ proves \eqref{harmonic}. More explicitly, the
numerator differs from $\min\{\log D,b(z)\}$ by at most
$3+1+\log 2$. Since $0\le H_D-\log D\le1$ and the minimum is
at most $\log D$, the error in \eqref{harmonic} is at most
$(5+\log 2)/H_D\le6/\log D$.

Choose $D_1$ so that the error in \eqref{harmonic} is smaller than
$\eta/3$ for all $D\ge D_1$. Then choose the remaining integers
successively with $\log D_j/\log D_{j+1}<\eta/3$.
For fixed $z$, let $j$ be the first index for which $b(z)<\log D_j$,
if such an index exists. The main terms in \eqref{harmonic} equal one
before $j$ and are less than $\eta/3$ after $j$. Set
\[
 t=s_{j-1}+(s_j-s_{j-1})\frac{b(z)}{\log D_j}.
\]
If there is no such $j$, set $t=1$. In both cases
$\max_i|f_{D_i}(z)-\theta_i(t)|<2\eta/3$.
Every vector $\theta(t)$ consists of an initial string of ones,
at most one entry in $(0,1)$, and a final string of zeros. This
description characterizes the image of $\theta$ and is preserved
by coordinatewise multiplication. In particular, when the two
fractional entries occur at the same index, their product gives
the new fractional entry. Thus for some $r$,
$\theta_i(r)=\theta_i(s)\theta_i(t)$ for every $i$. Multiplication
by $\theta_i(s)\in[0,1]$ preserves the error bound.
\end{proof}

\subsection{Polynomial estimates for paths of matrices}

We recall why the dilation theorem of Sz.-Nagy~\cite[Th\'eor\`eme~I, p.~88]{sznagy} gives
the matrix form of von Neumann's inequality. For a contraction $C$ on
a Hilbert space $\mathcal H$ and square matrices $B_0,\ldots,B_m$
of the same size, it states that
\begin{equation}\label{vn}
 \left\|\sum_{k=0}^m B_k\otimes C^k\right\|
 \le\max_{|z|=1}\left\|\sum_{k=0}^m z^k B_k\right\|.
\end{equation}
Indeed, on the countable Hilbert sum of copies of $\mathcal H$ the map
\[
 V(x_0,x_1,\ldots)=(Cx_0,(I-C^*C)^{1/2}x_0,x_1,\ldots)
\]
is an isometry, since the squared norms of the first two coordinates
add to $\norm{x_0}^2$. The first coordinate of $V^k x$ is $C^k x_0$.
To extend $V$ to a unitary $U$, adjoin countably many copies of
$(\ran V)^\perp$. Map the first copy isometrically onto
$(\ran V)^\perp$ and each subsequent copy onto its predecessor.
The compression of $U^k$ to the original first coordinate is $C^k$
for $k\ge0$. The spectral theorem bounds the norm of
$\sum_k B_k\otimes U^k$ by the right side of \eqref{vn}, and
compression gives the inequality.

The next estimate works for arbitrary matrix increments. Compression
of a unitary dilation preserves analytic powers, but need not preserve
mixed products of a contraction and its adjoint. We first estimate
the error in replacing the adjoint by an analytic expression in the
same contraction.

\begin{lemma}\label{lem:path-transfer}
Let $D_1,\ldots,D_\ell$ be as in Lemma~\ref{ramps} for $\eta>0$.
For square matrices $A_0,\ldots,A_\ell$ of the same size write
\[
 A(s)=A_0+\sum_{j=1}^\ell\theta_j(s)A_j,\qquad
 R=\max\left\{1,\sum_{j=0}^\ell\norm{A_j}\right\}.
\]
Given a Hilbert space contraction $C$ and numbers $0\le\beta_j\le1$,
set
\[
 A_{C,\beta}(s)=A_0\otimes I+
  \sum_{j=1}^\ell\theta_j(s)\beta_j A_j\otimes f_{D_j}(C).
\]
For every bounded family $\KK$ of matrix $*$-polynomials and $q\in\KK$,
\begin{align*}
 \max_s\norm{q(A_{C,\beta}(s))}
 &\le M_A(q)+C_R(\KK)
 \left(3\eta+\max_j|1-\beta_j|\right)
 \sum_{j=1}^\ell\norm{A_j}.
\end{align*}
\end{lemma}

\begin{proof}
Write $q(X)=\sum_w q_w\otimes w(X,X^*)$.
Let $\widetilde q(X,Y)=\sum_w q_w\otimes w(X,Y)$, with the
second variable now independent. If the four inputs have norm at
most $R$, the telescoping argument for \eqref{lip} gives
\[
 \norm{\widetilde q(X,Y)-\widetilde q(X_1,Y_1)}
 \le C_R(\KK)\max\{\norm{X-X_1},\norm{Y-Y_1}\}.
\]
Set $f_j=f_{D_j}$ within this proof.
By Lemma~\ref{ramps} with $s=1$, every $f_j(z)$ has imaginary
part of modulus at most $\eta$ on the unit circle. If $U$ is the
unitary dilation used in \eqref{vn}, then $f_j(C)-f_j(C)^*$ is
the compression of $f_j(U)-f_j(U)^*$. The spectral theorem gives
\begin{equation}\label{nearreal}
 \norm{f_j(C)-f_j(C)^*}\le2\eta .
\end{equation}

Fix $s$. Define two analytic matrix polynomials
\[
 X(z)=A_0+\sum_j\theta_j(s)\beta_j f_j(z)A_j,\qquad
 Y(z)=A_0^*+\sum_j\theta_j(s)\beta_j f_j(z)A_j^* .
\]
Write $X[C],Y[C]$ for the result of replacing $Bz^k$ by
$B\otimes C^k$ in each sum. All four operators $X[C],Y[C],X(z),Y(z)$
have norm at most $R$ for $|z|\le1$, by the nonnegative
coefficients of the $f_j$ and $f_j(1)=1$.
We have $X[C]=A_{C,\beta}(s)$, and \eqref{nearreal} gives
\[
 \norm{X[C]^*-Y[C]}\le 2\eta\sum_j\norm{A_j}.
\]
Thus we can replace $q(X[C])$ by $\widetilde q(X[C],Y[C])$
at a cost of at most $2\eta C_R(\KK)\sum_j\norm{A_j}$.

Substitution of $C$ for $z$ in analytic matrix polynomials
preserves products since
$(B\otimes C^k)(D\otimes C^h)=BD\otimes C^{k+h}$.
No commutativity of $B$ and $D$ is needed. The coefficient
matrices of $q$ act on a separate tensor factor.
Using \eqref{vn} on the polynomial
$z\mapsto\widetilde q(X(z),Y(z))$ therefore gives
\[
 \norm{\widetilde q(X[C],Y[C])}
 \le\max_{|z|=1}\norm{\widetilde q(X(z),Y(z))}.
\]
For each such $z$, Lemma~\ref{ramps} gives a single $r$ for all
increments. The coefficients $\theta_j(r)$ are real. Consequently
\[
 \max\{\norm{X(z)-A(r)},\norm{Y(z)-A(r)^*}\}
 \le\sum_j(\eta+|1-\beta_j|)\norm{A_j}.
\]
One more use of the two-variable estimate and
$\norm{q(A(r))}\le M_A(q)$ proves the result.
\end{proof}

\subsection{A distinguished coordinate and the killed chain}

We need a coordinate vector which is almost fixed for a prescribed
finite number of steps, yet has small projection onto the fixed
space. These two requirements can be met by varying two parameters
in a chain on words.

We use the binary de Bruijn--Bernoulli walk \cite[\S1]{rhodes}
together with the walk killed at the all-zero word. Let $0<p<1$
and let $L\ge2$ be an integer. Equip $\{0,1\}^L$ with the
product measure $\pi$ for which each letter is zero with probability
$p$. In $K=L^2(\{0,1\}^L,\pi)$ use the orthonormal basis
$\pi(x)^{-1/2}\one_{\{x\}}$ indexed by the words $x$. Denote the
constant unit vector by $v=\one$ and the basis vector corresponding
to the all-zero word by $e$. Define the transition operator $S$ by
\[
 (Sf)(x_1,\ldots,x_L)=
 p f(x_2,\ldots,x_L,0)+(1-p) f(x_2,\ldots,x_L,1).
\]
Deleting the first letter and appending an independent letter preserves
the product measure. Thus $Sv=S^*v=v$, and integration of the
pointwise inequality $|Sf|^2\le S(|f|^2)$ gives contractivity.
The matrix of $S$ is entrywise nonnegative.

After $L$ steps the distribution of the word is $\pi$ for every initial
word. Starting at the all-zero word, a return at time $k\le L$
requires precisely that all $k$ new letters be zero. Since the factors
from normalizing the indicator cancel in a diagonal entry, we obtain
\begin{equation}\label{markov}
 S^L=P_v,\qquad \ip{S^ke}{e}=p^k\quad(1\le k\le L),\qquad
 \ip{e}{v}=p^{L/2}.
\end{equation}

Let $C=(I-P_e)S(I-P_e)$. The factors $I-P_e$ erase the coordinate of
the all-zero word. Thus $C$ describes the chain killed upon a visit
to this word, including a visit at time zero. Both $C$ and $C^*$
annihilate $e$. In the coordinate basis $0\le C\le S$, so
$0\le C^k\le S^k$ for $k\ge1$ by multiplication of nonnegative
matrices.

\begin{lemma}\label{killed}
Let $\lambda=r(C)$ be the spectral radius of $C$. For fixed $p$,
$\lambda^L\to1$ as $L\to\infty$. There exist nonnegative real unit
vectors $a,b_*\in e^\perp$ with $Ca=\lambda a$, $C^*b_*=\lambda b_*$
and
\[
 \max\{\norm{a-v},\norm{b_*-v}\}\le\sqrt{2(1-\lambda^L)}.
\]
\end{lemma}

\begin{proof}
Start the chain with distribution $\pi$ and realize its successive
states as overlapping windows of length $L$ in an infinite sequence
of independent letters. For $n\ge1$, $\ip{C^nv}{v}$ is the probability
that each of the first $n+1$ windows contains a one. These windows
use the first $n+L$ letters.

Put $h=\lfloor L/2\rfloor$ and divide the sequence into consecutive
disjoint blocks of length $h$, starting at the first letter. Every
window of length $L$ contains a full block. Indeed, fewer than $h$
letters need be discarded at its left endpoint to reach the start of
a block, and $L\ge2h$. It is therefore sufficient that each of the
first $\lceil(n+L)/h\rceil$ blocks contain a one. The last block
may extend beyond the $n+L$ letters, which only strengthens this
sufficient condition. Independence yields
\[
 \norm{C^n}\ge\ip{C^nv}{v}\ge
 (1-p^h)^{\lceil(n+L)/h\rceil}.
\]
Take $n$th roots and let $n\to\infty$ with $L$ fixed. The spectral
radius formula and contractivity give
$1\ge\lambda^L\ge(1-p^h)^{L/h}>0$. The lower bound tends to one
as $L\to\infty$, since $p<1$ and $L/h\le3$.

The finite-dimensional Perron--Frobenius theorem applied to $C$ and
$C^*$ provides nonnegative real unit eigenvectors $a$ and $b_*$
for $\lambda$. They belong to $e^\perp$ because $\lambda>0$ and the
ranges of both matrices lie in $e^\perp$. Now
\[
 0\le\lambda^L a=C^L a\le S^L a=\ip{a}{v}v.
\]
Taking norms gives $\ip{a}{v}\ge\lambda^L$. Hence
$\norm{a-v}^2=2-2\ip{a}{v}\le2(1-\lambda^L)$.
The same proof applies to $b_*$ because $(C^*)^L\le(S^*)^L=P_v$.
\end{proof}

\subsection{A common eigenvalue on two independent directions}

Fix the integers from Lemma~\ref{ramps}. Until the end of Section~\ref{sec:copies} we abbreviate
$f_{D_j}$ to $f_j$, so that the index now refers to a subinterval.
Take $L>D_\ell$. Since both $p$ and $\lambda$ lie in $(0,1]$,
the number $c=\min_{1\le j\le\ell}\{f_j(p),f_j(\lambda)\}$ is positive.
Define
\begin{equation}\label{R}
 \beta_j=\frac{c}{f_j(\lambda)},\qquad
 R_j=cP_e+\beta_j f_j(C).
\end{equation}
For each $j$ we have $c\le\beta_j\le1$ and
$0\le R_j\le f_j(S)$ entrywise. Indeed, $f_j(C)$ vanishes in the row
and column of $e$ since $f_j(0)=0$. On the remaining coordinate square,
$\beta_j f_j(C)\le f_j(S)$ by positivity of the coefficients.
At the entry indexed by $(e,e)$, \eqref{markov} gives
$\ip{f_j(S)e}{e}=f_j(p)\ge c$.

The normalization in \eqref{R} gives, for every $j$,
\[
 R_je=R_j^*e=ce,\qquad R_ja=ca,\qquad R_j^*b_*=cb_* .
\]
We can make all $f_j(p)$ close to one by taking $p$ close to one.
With this $p$ fixed, increasing $L$ makes $p^{L/2}$ small and all
$f_j(\lambda)$ close to one by Lemma~\ref{killed}. Thus $c$ and every
$\beta_j$ can be made arbitrarily close to one. The same choice of
$L$ makes $a$ and $b_*$ arbitrarily close to each other.

\section{Preserving the coordinates and producing two copies}\label{sec:copies}

Fix a stage $(H,u,F)$, a tolerance $\delta$ and a family $\KK$ as in
Proposition~\ref{step}. Choose $0<\xi<\min\{1,\delta\}/100$.
We will embed the old space by tensoring with the distinguished
coordinate $e$ of the chain. Its role on $\C u$ is to approximate a
fixed vector for both the transition and its adjoint. On $E=u^\perp$,
the common eigenvalue in \eqref{R} will produce two identical copies
of the old nilpotent path, up to a scalar. We will separate these
copies before coupling them in Section~\ref{sec:couple}.

\subsection{A positive path on a product space}

Take a partition $0=s_0<\cdots<s_\ell=1$ on which $F$ is piecewise
affine. In this subsection and the next, write $\alpha_j$ and $N_j$ for
the increments of $\alpha$ and $t$ in \eqref{stage},
\[
 \alpha_j=\alpha(s_j)-\alpha(s_{j-1}),\qquad
 N_j=t(s_j)-t(s_{j-1}) .
\]
Each increment $\alpha_jP_u+N_j$ is entrywise nonnegative. Pairing
it against $u$ on both sides gives $\alpha_j\ge0$. Since $F(0)=0$
and $\alpha(1)=1$, we obtain
\[
 \sum_j\alpha_j=1,\qquad
 \alpha(s)=\sum_j\theta_j(s)\alpha_j,\qquad
 t(s)=\sum_j\theta_j(s)N_j .
\]
Use the polynomials and the chain of Section~\ref{sec:markov} to
define on $H\otimes K$ the path
\begin{equation}\label{base}
 G(s)=\sum_{j=1}^\ell\theta_j(s)
 \left[\alpha_jP_u\otimes f_j(S)+N_j\otimes R_j\right].
\end{equation}
To check monotonicity in the product basis, write the $j$th increment
as
\[
 \alpha_jP_u\otimes(f_j(S)-R_j)
       +(\alpha_jP_u+N_j)\otimes R_j .
\]
Both terms have nonnegative entries by \eqref{R} and the domination
proved there. Moreover $N_ju=N_j^*u=0$ and
$f_j(S)v=f_j(S)^*v=v$. Thus both $G(s)$ and $G(s)^*$ act on the
strictly positive unit vector $u\otimes v$ by $\alpha(s)$.
The estimate following Definition~\ref{def:stage} gives
$\norm{G(s)}=\alpha(s)\le1$.

The orthogonal complement of $u\otimes v$ splits into
$\C u\otimes v^\perp$ and $E\otimes K$. Both summands reduce $G(s)$,
that is, they are invariant under $G(s)$ and $G(s)^*$.
On the first, the path consists of polynomials without constant term
in $S|_{v^\perp}$, whose $L$th power is zero by \eqref{markov}.
On the second, each $N_j|_E$ is strictly lower triangular in the same
basis of $E$. A product of $d$ such matrices vanishes, so the $d$th
power of this restriction of $G(s)$ is zero as well.

Define the coordinate inclusion $\iota_0:H\to H\otimes K$ by
$\iota_0x=x\otimes e$.

\begin{lemma}\label{lem:product}
The parameters in \eqref{base} can be chosen so that
\begin{gather*}
 M_G(q)\le M_F(q)+\xi\quad(q\in\KK),\\
 \max\big\{\norm{G(1)\iota_0-\iota_0 F},
            \norm{G(1)^*\iota_0-\iota_0 F^*}\big\}<\xi,\\
 p^{L/2}<\xi,\qquad 1-c<\xi,\qquad
 \norm{a-v}<\xi,\qquad \norm{a-b_*}<\xi|\ip{a}{b_*}|.
\end{gather*}
\end{lemma}

\begin{proof}
First consider the polynomial bound. Put
$\Lambda=\sum_j\norm{N_j}$ and $R=1+\Lambda$. In fact, \eqref{schur} gives
$\norm{N_j}\le\alpha_j$ since $N_j|_E$ is the restriction of the
$j$th increment to $E$. Thus $\Lambda\le1$. Use Lemma~\ref{ramps} with
a tolerance $\eta>0$ to be specified below.
The decomposition
\[
 H\otimes K=(\C u\otimes K)\oplus(E\otimes\C e)
                                  \oplus(E\otimes e^\perp)
\]
reduces $G(s)$ for all $s$, since $R_je=R_j^*e=ce$.
We estimate $q(G(s))$ on each summand.

On $\C u\otimes K$ the path identifies with
$\sum_j\theta_j(s)\alpha_j f_j(S)$. Apply Lemma~\ref{lem:path-transfer}
to $\alpha(s)$, viewed as a scalar matrix path, with all multipliers
equal to one. Since $\norm{q(\alpha(r))}\le M_F(q)$ for each $r$ and
$\sum_j\alpha_j=1$, the bound is $M_F(q)+3C_R(\KK)\eta$.

On $E\otimes\C e$ the path identifies with $c\,t(s)|_E$.
The distance to $t(s)|_E$ is at most $1-c$, so \eqref{lip} gives
the bound $M_F(q)+C_R(\KK)(1-c)$.

On $E\otimes e^\perp$ the path is
$\sum_j\theta_j(s)\beta_j N_j|_E\otimes f_j(C|_{e^\perp})$.
The restriction of $C$ here is a contraction. Apply
Lemma~\ref{lem:path-transfer} to $t(s)|_E$ and use
$\max_j|1-\beta_j|\le1-c$. Taking the maximum over the three
summands gives
\[
 M_G(q)\le M_F(q)+C_R(\KK)
    \max\{3\eta,1-c,(3\eta+1-c)\Lambda\}.
\]

We next estimate the two errors on the old coordinates.
For $x\in E$ we have
\[
 G(1)\iota_0x=\iota_0 c t x,\qquad
 G(1)^*\iota_0x=\iota_0 c t^*x .
\]
Each error on $E$ is at most $1-c$. For $u$, use $Fu=F^*u=u$.
Both $f_j(S)$ and $f_j(S)^*$ are contractions with the same real
diagonal entry $f_j(p)$ at $e$. Expanding squared norms yields
\[
 \max\{\norm{f_j(S)e-e},\norm{f_j(S)^*e-e}\}
     \le \sqrt{2(1-f_j(p))}.
\]
Hence the errors on $\C u$ are at most
$\sum_j\alpha_j\sqrt{2(1-f_j(p))}\le\sqrt{2(1-c)}$.
For each of the two maps the errors on $E$ and $\C u$ take values
in orthogonal summands, so their maximum bounds the full norm.

Choose $0<\eta<1$ so small that
$4C_R(\KK)(1+\Lambda)\eta<\xi$ and $\sqrt{2\eta}<\xi$.
Fix the polynomials furnished by Lemma~\ref{ramps} for this $\eta$.
Next choose $p<1$ close enough to one that $f_j(p)>1-\eta$
for all $j$. For this $p$, take $L>D_\ell$ large enough that
$f_j(\lambda)>1-\eta$ for all $j$ and $p^{L/2}<\xi$.
Then $1-c<\eta<\xi$. By Lemma~\ref{killed}, $\norm{a-v}\to0$,
$\norm{a-b_*}\to0$ and $\ip{a}{b_*}\to1$ as $L\to\infty$,
so all the required
inequalities hold for sufficiently large $L$.
\end{proof}

\subsection{Recovering a matrix path at a single endpoint}
We now prove the reverse approximation. It will hold at $G(1)$
even though the prescribed matrices range over the entire path.
The construction uses the one-letter functions on the same space
$K$.

\begin{lemma}\label{realization}
In Lemma~\ref{lem:product} we can arrange, in addition, that for
each $s\in[0,1]$ there is a unit vector $h_s\in e^\perp$ such that
the isometry $W_s x=x\otimes h_s$ satisfies
\[
 \err(G(1),F(s);W_s)<\xi .
\]
\end{lemma}
\begin{proof}
Write $\eta$ for the tolerance in Lemma~\ref{ramps} used in
the proof of Lemma~\ref{lem:product}. We may decrease it before
choosing the polynomials. We first see how to reach a prescribed
parameter $s$ on the unit
circle. Each $f_j(1)=1$, while $f_j(-1)<0$ by grouping the alternating
sum in pairs. By continuity along the upper semicircle there is a
point $\zeta$ with $|\zeta|=1$ and
\[
 \sum_j\re f_j(\zeta)=\sum_j\theta_j(s).
\]
Use Lemma~\ref{ramps} at parameter one to find $r$ for which
$\max_j|f_j(\zeta)-\theta_j(r)|<\eta$. All differences
$\theta_j(r)-\theta_j(s)$ have the same weak sign. Hence
\[
 \max_j|\theta_j(r)-\theta_j(s)|
 \le\left|\sum_j(\theta_j(r)-\theta_j(s))\right|\le\ell\eta .
\]
It follows that
\begin{equation}\label{hit}
 \max_j|f_j(\zeta)-\theta_j(s)|\le(\ell+1)\eta .
\end{equation}
The same estimate holds at $\bar\zeta$ since $f_j$ has real
coefficients. We need no continuity in the choice of $\zeta$ as
$s$ varies.

For $1\le i\le L$ put
\[
 \chi_i(x)=\frac{\one_{\{x_i=0\}}-p}{\sqrt{p(1-p)}} .
\]
These functions are orthonormal by independence and centering.
The transition sends $\chi_i$ to $\chi_{i+1}$ for $i<L$ and
$\chi_L$ to zero. The adjoint prepends an independent letter and
deletes the last one. This follows by summing the defining inner
product against the product measure. Thus $S^*\chi_i=\chi_{i-1}$
for $i>1$ and $S^*\chi_1=0$. The unit vector
$g=L^{-1/2}\sum_{i=1}^L\zeta^{i-1}\chi_i$ satisfies
\[
 \norm{Sg-\bar\zeta g}=\norm{S^*g-\zeta g}=L^{-1/2}.
\]
Only the first and the last coefficient, respectively, contribute.

Let $Q_e=I-P_e$. As the all-zero word has probability $p^L$,
\[
 |\ip{g}{e}|\le b_L,\qquad b_L=\sqrt{(1-p)/p}\,\sqrt L\,p^{L/2}.
\]
For large $L$ we have $b_L<1$, so we can set $h_s=Q_eg/\norm{Q_eg}$.
Since $\ip{h_s}{g}=\norm{Q_eg}$,
\[
 \norm{h_s-g}^2=2\left(1-\sqrt{1-|\ip{g}{e}|^2}\right)
 \le 2b_L^2 .
\]
Put $r_L=L^{-1/2}+4b_L$. For $A=S$, changing $g$ to $h_s$
in either of the preceding approximate eigenvector equations costs
at most $2\norm{h_s-g}$. Hence
\[
 \max\{\norm{Ah_s-\bar\zeta h_s},\norm{A^*h_s-\zeta h_s}\}
 \le r_L .
\]
Since $h_s\in e^\perp$ and $C=Q_e S Q_e$,
\[
 (C-\bar\zeta I)h_s=Q_e(S-\bar\zeta I)h_s,\qquad
 (C^*-\zeta I)h_s=Q_e(S^*-\zeta I)h_s .
\]
The same bounds therefore hold for $A=C$, uniformly in $\zeta$.
For either choice of $A$ the error in the $k$th power is at most
$k r_L$ by telescoping. Multiplying by $1/(k H_{D_j})$ and summing
gives
\[
 \norm{f_j(A)h_s-f_j(\bar\zeta)h_s}
 \le \frac{D_j}{H_{D_j}}r_L ,
\]
and the adjoint estimate uses $f_j(\zeta)$. On $e^\perp$ the
factor $\beta_j$ in $R_j$ costs at most $1-c$ more.
Combining these estimates with \eqref{hit}, the errors in replacing
either $f_j(S)$ or $R_j$ and their adjoints on $h_s$ by
$\theta_j(s)I$ are at most
\[
 (\ell+1)\eta+(1-c)+r_L\max_j D_j/H_{D_j}.
\]
By \eqref{schur} applied to the increments of $F$ we have
$\norm{N_j}\le\alpha_j$ and $\sum_j\alpha_j=1$. Formula \eqref{base}
therefore bounds the errors on $\C u$ and $E$ separately by this
last expression. The two error ranges are orthogonal. In the choices
of Lemma~\ref{lem:product} first require $(\ell+2)\eta<\xi/2$.
After fixing $p$ and the polynomials, increase $L$ so that the last
term is below $\xi/2$. Since $1-c<\eta$, this proves the assertion.
\end{proof}

\subsection{A strictly increasing path}

We now add space for the two companion matrices of
Section~\ref{sec:couple}. At the same time we arrange for every
coordinate entry of the path to have strictly positive slope on
each affine piece. This will allow perturbations in an auxiliary
basis while preserving monotonicity in the coordinate basis.

Fix the parameters from Lemmas~\ref{lem:product} and~\ref{realization}. Choose integers
$m\ge\max\{L,d,2\}$ and $M>md$ for the two block lengths. Take
an integer $b$ large enough that
\[
 (\dim H)(\dim K)(b-1)\ge (m+M-2)d+1 .
\]
Write $e_1$ for the first coordinate vector in $\C^b$. Take a real
unit vector $w\in\C^b$ with strictly positive entries and
$\norm{w-e_1}<\xi$. Put
\[
 \widehat H=H\otimes K\otimes\C^b,\qquad \widehat u=u\otimes v\otimes w,\qquad
 \iota x=x\otimes e\otimes e_1 .
\]
Then $\iota$ is a coordinate inclusion and
$\norm{\iota^*\widehat u}=p^{L/2}|\ip{w}{e_1}|<\xi$.

Let $\rho(s)=\max\{0,2s-1\}$. For $0<\tau<\xi$ define
\begin{equation}\label{margin}
 G_0(s)=(1-\tau)G(\rho(s))\otimes P_w+\tau sP_{\widehat u}.
\end{equation}
This path is contractive by the triangle inequality. The first
summand is entrywise nondecreasing, and the second gives every
entry a slope at least
$\gamma=\tau\min_{i,j}\widehat u_i \widehat u_j>0$ on every affine piece.
The line $\C \widehat u$ reduces $G_0(s)$ and the action there is
multiplication by $\widehat\alpha(s)=(1-\tau)\alpha(\rho(s))+\tau s$.
Write $\widehat E=(\widehat u)^\perp$ and $G_{\perp}(s)=G_0(s)|_{\widehat E}$.
In particular $G_{\perp}(s)=0$ for $0\le s\le1/2$.

We claim that $\tau$ can be fixed so as to ensure
\begin{equation}\label{g0}
 \begin{gathered}
 M_{G_0}(q)\le M_F(q)+2\xi\quad(q\in\KK),\\
 \max\big\{\norm{G_0(1)\iota-\iota F},
           \norm{G_0(1)^*\iota-\iota F^*}\big\}<5\xi .
 \end{gathered}
\end{equation}
Indeed $G(\rho(s))\otimes P_w$ is the orthogonal sum of a copy
of $G(\rho(s))$ and a zero operator. Its polynomial bound is at
most $M_F(q)+\xi$ by Lemma~\ref{lem:product} and $\norm{q(0)}\le M_F(q)$.
The change in \eqref{margin} has norm at most $2\tau$ uniformly in
$s$. Choose $\tau$ with $2\tau C_1(\KK)<\xi$ and use \eqref{lip}.
For the endpoint, the difference before this change, applied to $x$,
is
\[
 (G(1)\iota_0-\iota_0F)x\otimes P_we_1
       +\iota_0Fx\otimes(P_we_1-e_1).
\]
The same formula holds with $G(1)^*$ and $F^*$. Since
$\norm{P_we_1-e_1}\le\norm{w-e_1}<\xi$, each of the two endpoint
errors after the change is less than $2\xi+2\tau<4\xi$.
This proves \eqref{g0}.

\subsection{Separating the two copies}

The subspace $\operatorname{span}\{e,a\}$ is invariant for each $R_j$.
Since $R_j^*e=ce$ and $R_j^*b_*=cb_*$, the space
$\{e,b_*\}^\perp$ is also invariant. It is a complement because
$\ip{a}{b_*}\ne0$ by Lemma~\ref{lem:product}. To work with
orthogonal summands we map $W=\{e,a\}^\perp$ onto this complement
by a similarity close to the identity.

On $K$ define $Y$ to fix $e,a$ and to satisfy
\[
 Yz=z-a\,\frac{\ip{z}{b_*}}{\ip{a}{b_*}}
       \qquad(z\in W).
\]
For $z\in W$, $\ip{z}{b_*}=\ip{z}{b_*-a}$. Thus
$\norm{Y-I}\le\norm{a-b_*}/|\ip{a}{b_*}|<\xi$.
Since $Y-I$ has range in $\C a$ and vanishes there, $(Y-I)^2=0$.
Hence $Y^{-1}=I-(Y-I)$. Directly $Y W\subset\{e,b_*\}^\perp$,
and equality follows by dimension. Consequently $Y^{-1}R_jY$
is block diagonal on $\operatorname{span}\{e,a\}\oplus W$ and
equals $cI$ on the first summand.

Let $X$ act as $I_E\otimes Y\otimes I_{\C w}$ on
$E\otimes K\otimes\C w$ and as the identity on its orthogonal
complement in $\widehat H$. This real invertible operator fixes $\widehat u$,
preserves $\widehat E$ and satisfies $\norm{X^{\pm1}-I}<\xi$.
We use the same symbol for its restriction to $\widehat E$. Define
\[
 J_\pm x=x\otimes\frac{e\pm a}{\sqrt2}\otimes w
       \qquad(x\in E).
\]
Since $e$ and $a$ are orthogonal unit vectors, these maps are
isometries into $\widehat E$ with orthogonal ranges. The operator $X$ fixes
both ranges pointwise. The normalized sum sends $x$ to
$x\otimes e\otimes w$, so
\[
 \left\|\iota|_E-\frac{J_-+J_+}{\sqrt2}\right\|
   =\norm{e_1-w}<\xi .
\]

Put $\omega=(1-\tau)c$ and $A(s)=\omega\,t(\rho(s))|_E$.
Let $Z_0(s)$ denote the restriction of $X^{-1}G_{\perp}(s)X$ to
\[
 (\C u\otimes v^\perp\otimes\C w)
       \oplus (E\otimes W\otimes\C w).
\]
Both summands are invariant by the preceding decomposition and
\eqref{base}. On $E\otimes\operatorname{span}\{e,a\}\otimes\C w$
the conjugated path acts as $A(s)$ on the first factor and the
identity on the other two factors. On $H\otimes K\otimes w^\perp$
it vanishes. This proves the orthogonal direct sum decomposition
\begin{equation}\label{blocks}
 U_0(s):=X^{-1}G_{\perp}(s)X
    \simeq A(s)\oplus A(s)\oplus Z_0(s)\oplus0 ,
\end{equation}
where the first two summands are $J_-E$ and $J_+E$ in that order.
In particular $U_0(s)J_\pm=J_\pm A(s)$ and
$J_\pm^*U_0(s)=A(s)J_\pm^*$. The last summand has dimension
at least $(m+M-2)d+1$ by the choice of $b$.

Finally, all $Z_0(s)$ are strictly lower triangular in one real
orthonormal basis. On the first summand in the definition of $Z_0(s)$
they are polynomials without constant term in $S|_{v^\perp}$.
An orthonormal basis adapted to the increasing kernels of the powers
of this real nilpotent, taken in reverse order, makes it strictly
lower triangular. On the second summand every term strictly increases
the triangular index in $E$, irrespective of its action on $W$.
These arguments give $Z_0(s)^{\max\{L,d\}}=0$ for every $s$.
Contractivity of $G_0(s)$ also gives
$\norm{U_0(s)}\le(1+\xi)^2<2$.

\section{Polynomial interpolation and the finite extension}\label{sec:couple}

A polynomial in $U_0(s)$ acts in exactly the same way on the two
copies of $A(s)$ in \eqref{blocks}. We first enlarge the copies
to blocks of different lengths. For each block we construct
a polynomial whose value approximates $A(s)^2$ on the original
copy and is small on the other block. The same polynomials work
along the entire path. We then join the blocks to obtain a cyclic
nilpotent at the endpoint.

\subsection{Companion matrices}

We use the companion matrix identity of Tradacete
\cite[Lemma~2.1]{trad}. Here we need two block lengths and one
extra power of the matrix. The lengths let us distinguish the
blocks, and the extra power will isolate the original copy
uniformly along the path.
For an integer $k\ge2$, let $E^{\oplus k}$ be the orthogonal sum of $k$ copies
of $E$, numbered from $0$ to $k-1$. Given $\epsilon>0$ and a matrix
$A$ on $E$ satisfying $A^d=0$, define $B=B_{k,\epsilon}(A)$ by
\[
 B(x_0,\ldots,x_{k-1})
 =(Ax_0+\epsilon A x_{k-1},\epsilon x_0,\ldots,\epsilon x_{k-2}).
\]
Let $Y_A=\diag(A,\ldots,A)$ on $E^{\oplus k}$. For $0\le i<k$ denote by
$\pi_i:E^{\oplus k}\to E$ the projection onto the $i$th copy. Directly from the
definition,
\[
 \pi_0B=A\pi_0+\epsilon A\pi_{k-1},\qquad
 \pi_i B=\epsilon\pi_{i-1}\quad(1\le i<k).
\]
For $0\le i<k$ we have
$\pi_i B^i=\epsilon^i\pi_0$ and
$\pi_{k-1}B^{k-1-i}=\epsilon^{k-1-i}\pi_i$. Thus
\begin{align*}
 \pi_iB^k&=\epsilon^i\pi_0B^{k-i}\\
 &=\epsilon^i A\pi_0B^{k-1-i}
      +\epsilon^{i+1}A\pi_{k-1}B^{k-1-i}\\
 &=A\pi_i B^{k-1}+\epsilon^k A\pi_i .
\end{align*}
It follows that $B^k=Y_A(B^{k-1}+\epsilon^k I)$.
Since $Y_A$ commutes with $B$ and $Y_A^d=0$, taking the $d$th
power gives $B^{kd}=0$.
Consequently $(I+\epsilon^{-k}B^{k-1})^{-1}$ is a finite geometric
sum. It follows that the polynomial below recovers $Y_A$.
\begin{equation}\label{companion}
 h_{k,\epsilon}(z)=\epsilon^{-k} z^k
 \sum_{j=0}^{kd-1}(-\epsilon^{-k}z^{k-1})^j ,
 \qquad h_{k,\epsilon}(B)=Y_A .
\end{equation}
In particular, $h_{k,\epsilon}$ is divisible by $z^k$ and depends
only on $k,\epsilon,d$. Multiplication by one more power of $B$
will concentrate the action of $Y_A$ on the zeroth copy.

\subsection{Distinguishing the two copies}

Recall that $m\ge\max(L,d,2)$ and $M>md$. The last summand in
\eqref{blocks} has dimension at least $(m+M-2)d+1$. Choose
orthogonal subspaces in it, with real orthonormal bases, to enlarge
$J_-E$ to $E^{\oplus m}$ and $J_+E$ to $E^{\oplus M}$. In each enlargement the original
copy has index zero. At least one dimension of the zero summand
remains unused. Write $k_-=m$ and $k_+=M$.

For $\nu\in\{-,+\}$ let $\epsilon_\nu>0$ and define a path on
$E^{\oplus k_\nu}$ by
\[
 B_\nu(s)=
 \begin{cases}
 2s B_{k_\nu,\epsilon_\nu}(0),&0\le s\le 1/2,\\
 B_{k_\nu,\epsilon_\nu}(A(s)),&1/2\le s\le1.
 \end{cases}
\]
The formulas agree at $1/2$ since $A(s)=0$ throughout the first
half. Write $A_\nu^0(s)=A(s)\oplus0$ on this enlarged block.
Replacing $A_\nu^0(s)$ by $B_\nu(s)$ on both blocks in $U_0(s)$,
while retaining $Z_0(s)$ and the unused zero summand, defines $U(s)$.

For a continuous piecewise affine matrix path $Z$ let
$\norm{Z}_\infty=\max_s\norm{Z(s)}$, and let $\operatorname{sl}(Z)$
be the largest operator norm of its slopes on the affine pieces.
These quantities will control the change of the endpoint and the
change of each entry along the path, respectively.

\begin{lemma}\label{lem:select}
Put $h_\nu=h_{k_\nu,\epsilon_\nu}$ and
$W_\nu(s)=U(s)h_\nu(U(s))$ for $\nu\in\{-,+\}$. Given $\zeta>0$,
we can choose $\epsilon_-,\epsilon_+>0$ so that, for both signs,
\begin{equation}\label{select}
 \max_s\norm{W_\nu(s)-J_\nu A(s)^2 J_\nu^*}<\zeta .
\end{equation}
At the same time, $\norm{U-U_0}_\infty$ and
$\operatorname{sl}(U-U_0)$ can be made arbitrarily small.
\end{lemma}

\begin{proof}
For $s\ge1/2$ the difference $B_\nu(s)-A_\nu^0(s)$ maps $x$ to
\[
 \epsilon_\nu\big(A(s)x_{k_\nu-1},x_0,\ldots,x_{k_\nu-2}\big).
\]
Its norm is at most $\epsilon_\nu$ because
$\norm{A(s)}\le\omega\le1$. Its slope on each affine piece has norm
at most $\epsilon_\nu\operatorname{sl}(A)$. For $s\le1/2$ the
difference is $2s\epsilon_\nu$ times a shift of norm one. Thus, with
$\epsilon_0=\max(\epsilon_-,\epsilon_+)$,
\begin{equation}\label{eq:companion-size}
 \norm{U-U_0}_\infty\le\epsilon_0,\qquad
 \operatorname{sl}(U-U_0)\le\epsilon_0\max\{2,\operatorname{sl}(A)\}.
\end{equation}

Set $q_\nu(z)=z h_\nu(z)$. On the block with index $\nu$ and for
$s\ge1/2$, \eqref{companion} gives
\[
 q_\nu(B_\nu(s))=
 B_\nu(s)\diag(A(s),\ldots,A(s)).
\]
Replacing $B_\nu(s)$ on the right by $A_\nu^0(s)$ changes this
product by at most $\epsilon_\nu$ and leaves $A(s)^2$ on the
zeroth copy and zero elsewhere. For $s\le1/2$ both the product
$q_\nu(B_\nu(s))$ and the desired operator vanish, since
$B_\nu(s)^{k_\nu}=0$ and $A(s)=0$.
Furthermore, both $q_\nu$ annihilate $Z_0(s)$ and the unused zero
summand since $Z_0(s)^m=0$.

It remains to estimate each polynomial on the opposite block.
The relation $B_-(s)^{md}=0$ holds on both halves of the path and
$M>md$, so $q_+(B_-(s))=0$. Fix $\epsilon_-$ first. The polynomial
$q_-$ is now fixed, and $q_-(A_+^0(s))=0$ because $m\ge d$.
For $0<\epsilon_+<1$, both $B_+(s)$ and $A_+^0(s)$ have norm at
most two. Applying \eqref{lip} with the identity map gives
\[
 \max_s\norm{q_-(B_+(s))}
 \le C_2(\{q_-\})\norm{B_+-A_+^0}_\infty
 \le C_2(\{q_-\})\epsilon_+ .
\]
Choose $\epsilon_-<\zeta$ and then
$\epsilon_+<\min(1,\zeta/C_2(\{q_-\}))$, imposing the desired
bounds from \eqref{eq:companion-size} on each choice. The norm on
an orthogonal block sum is the maximum of the block norms. This
proves \eqref{select}.
\end{proof}

We record the order of the choices before joining the blocks.
First we choose the accuracy of the averages, then their degrees,
the bias $p$ and the word length $L$. We next fix the block lengths,
the extra coordinates and the slope margin in \eqref{margin}.
This fixes $\omega$. For $z^2\ell(z)\in\JJ_F$, the polynomials
$\ell(z/\omega)$ now form a compact family in coefficient space,
so we can bound their coefficients before specifying $\zeta$ in
Lemma~\ref{lem:select}. We choose $\epsilon_-$ first and
$\epsilon_+$ second. Only then do we estimate the full family
of lifting polynomials and choose the coupling parameter $\kappa$.

\subsection{Joining the blocks}

\begin{proof}[Proof of Proposition~\ref{step}]
We first specify the form of the perturbation. We then choose its
size uniformly for all pairs of polynomials in $\JJ_F$.

\smallskip
\noindent\emph{The triangular order.}
Let $\widehat d=\dim \widehat E$. Choose an ordered real orthonormal basis
$f_1,\ldots,f_{\widehat d}$ of $\widehat E$ by placing the minus block first, then
one unused zero coordinate, then the block for $Z_0(s)$ in its common
triangular order and the remaining unused coordinates, and finally
the plus block. Within a companion block order the basis vectors
lexicographically by the triangular index in $E$ and then by the
copy index. A shift from copy $j$ to $j+1$ increases the second
index while preserving the first. Each term involving $A(s)$
strictly increases the first index, even when it returns to copy
zero. Hence every $U(s)$ is strictly lower triangular in this basis.

Let $V f_j=f_{j+1}$ for $j<\widehat d$ and $Vf_{\widehat d}=0$. For $\kappa>0$ put
\[
 U_\kappa(s)=U(s)+\kappa sV,\qquad
 \widehat t(s)=XU_\kappa(s)X^{-1},\qquad
 \widehat F(s)=\widehat\alpha(s)P_{\widehat u}+\widehat t(s),
\]
where $\widehat t(s)$ is extended by zero on $\C \widehat u$. Each first subdiagonal
entry of $U_\kappa(1)$ is the corresponding entry of $U(1)$ plus
$\kappa$. We exclude the finitely many values of $\kappa$ for which
one of these sums vanishes. For every other choice the bottom left
entry of $U_\kappa(1)^{\widehat d-1}$ is a nonzero product, so the endpoint
has nilpotency index $\widehat d$.

To pass to a real orthonormal basis for $\widehat t(s)$, let
$\mathcal L_j=\operatorname{span}\{X f_j,\ldots,X f_{\widehat d}\}$ and
$\mathcal L_{\widehat d+1}=\{0\}$. The inclusions
$\widehat t(s)\mathcal L_j\subseteq\mathcal L_{j+1}$ hold for all $s$.
Applying Gram--Schmidt to $Xf_{\widehat d},\ldots,Xf_1$ in this order and
reversing the resulting list gives an orthonormal basis whose tails
span precisely the $\mathcal L_j$. The whole path is strictly lower
triangular in this basis. Similarity preserves the nilpotency index
$\widehat d$ at $s=1$, so the product of the first subdiagonal entries in
this basis is again nonzero.

\smallskip
\noindent\emph{Positivity and the old coordinates.}
For part (i), choose a number $a_0>0$ so small that
\[
 (1+\xi)^2 a_0<\min\{\gamma/2,\xi/C_1(\KK)\},\qquad
 \norm{U_0}_\infty+a_0<2 .
\]
Here $\gamma$ is the positive lower bound on the slopes of the
entries of $G_0$ from \eqref{margin}. Require
\[
 \max\{\norm{U-U_0}_\infty,\operatorname{sl}(U-U_0)\}<a_0/2,
 \qquad 0<\kappa<a_0/2 .
\]
Then $\norm{U_\kappa-U_0}_\infty<a_0$. On $\widehat E$ the difference
$\widehat F-G_0$ is $X(U_\kappa-U_0)X^{-1}$, and on $\C \widehat u$ it is zero.
On a common refinement of the affine pieces, the absolute value of
each coordinate slope of $\widehat F-G_0$ is bounded by
\[
 \norm X\norm{X^{-1}}\big(\operatorname{sl}(U-U_0)+\kappa\big)
 <(1+\xi)^2a_0<\gamma/2 .
\]
Thus the entries of $\widehat F$ start at zero and increase with slopes
at least $\gamma/2$. Together with the triangular order and
$\widehat\alpha(1)=1$, this proves all the conditions of
Definition~\ref{def:stage}. With entrywise positivity restored,
\eqref{schur} gives $\norm{\widehat F(s)}=\widehat\alpha(s)\le1$.

We have $\norm{\widehat F-G_0}_\infty<\xi/C_1(\KK)\le\xi$, and the same
bound holds for the adjoint paths. Hence \eqref{g0} gives
\[
 \max\{\norm{\widehat F(1)\iota-\iota F},
        \norm{\widehat F(1)^*\iota-\iota F^*}\}<6\xi<\delta .
\]
The remaining estimates in \eqref{incl} and \eqref{inclbis}
were obtained in Section~\ref{sec:copies}. Finally, by \eqref{lip}
at radius one and \eqref{g0},
\[
 M_{\widehat F}(q)\le M_{G_0}(q)+\xi\le M_F(q)+3\xi
 \qquad(q\in\KK),
\]
which proves \eqref{old}.

For part (iv), let $V_s x=W_s x\otimes w$, with $W_s$ from
Lemma~\ref{realization}. Its range is orthogonal to $\iota H$
because $h_s\perp e$. The restriction of $G(1)\otimes P_w$ to the
space with last factor $w$ acts there as $G(1)$, and the same
holds for the adjoint. By \eqref{margin} and the perturbation
bound just proved,
\[
 \err(\widehat F(1),F(s);V_s)<\xi+2\tau+\xi<\delta .
\]
This proves \eqref{recover} for all $s$ without further choices.

\smallskip
\noindent\emph{Simultaneous lifting.}
For part (ii), take $A_-,A_+\in\Acal_F$ and choose
$p_-,p_+\in\JJ_F$ with $A_\nu=p_\nu(t)|_E$.
Write $p_\nu(z)=z^2\ell_\nu(z)$, taking $\ell_\nu=0$ when
$p_\nu=0$. For $p=(p_-,p_+)$ define
\begin{align*}
 D_p(s)&=\sum_{\nu\in\{-,+\}}
 J_\nu p_\nu(t(\rho(s))|_E)J_\nu^*,\\
 g(z)&=\omega^{-2}\sum_{\nu\in\{-,+\}}
 z h_\nu(z)\ell_\nu(z/\omega).
\end{align*}
The two terms of $D_p(s)$ act on orthogonal summands, so
$\norm{D_p}_\infty\le1$. We will choose the parameters, independently
of $p$, so that
\begin{equation}\label{eq:liftbefore}
 \max_s\norm{g(U_\kappa(s))-D_p(s)}<\xi .
\end{equation}

The number $\omega>0$ is already fixed. The family
$\mathcal H=\{\ell(z/\omega)\mid z^2\ell(z)\in\JJ_F\}$ is compact
in coefficient space since deleting the first two zero coefficients
and rescaling is continuous. Put
\[
 C_0=1+\max_{r\in\mathcal H}\sum_{j\ge0}2^j|[z^j]r|.
\]
This bounds the norms of the evaluations of $\mathcal H$ on the
ball of radius two, which contains $U_0(s),U(s),U_\kappa(s)$.

First consider $g(U(s))=\omega^{-2}\sum_\nu W_\nu(s)\ell_\nu(U(s)/\omega)$. By \eqref{select}, replacing each
$W_\nu(s)$ by $J_\nu A(s)^2J_\nu^*$ costs at most
$2\zeta C_0/\omega^2$ in total. Next replace $U(s)$ by $U_0(s)$
in the factors $\ell_\nu(U(s)/\omega)$. By \eqref{lip} and
$\norm{A(s)}\le\omega$, the additional error is at most
$2C_2(\mathcal H)\norm{U-U_0}_\infty$. Indeed, $\mathcal H$
already incorporates the change of variable $z\mapsto z/\omega$,
and the factor $\omega^{-2}$ is canceled by $\norm{A(s)^2}\le\omega^2$.
Each $J_\nu E$ reduces $U_0(s)$ by \eqref{blocks}. In particular,
\[
 U_0(s)J_\nu=J_\nu A(s),\qquad
 J_\nu^*U_0(s)=A(s)J_\nu^*.
\]
Using the second identity in each term gives
\begin{align*}
 &\omega^{-2}J_\nu A(s)^2J_\nu^*\ell_\nu(U_0(s)/\omega)\\
 &\qquad=J_\nu (A(s)/\omega)^2\ell_\nu(A(s)/\omega)J_\nu^*
 =J_\nu p_\nu(t(\rho(s))|_E)J_\nu^* .
\end{align*}
The sum of these terms is $D_p(s)$.

Choose $\zeta$ so that $2\zeta C_0/\omega^2<\xi/4$.
Lemma~\ref{lem:select} now allows us to choose $\epsilon_-$
and then $\epsilon_+$ to meet the requirements of part (i) and
$2C_2(\mathcal H)\norm{U-U_0}_\infty<\xi/4$.
With the two polynomials $h_\nu$ fixed, the family $\mathcal G$ of
all $g$ obtained as $p$ varies is compact and of bounded degree.
The cost of replacing $U(s)$ by $U_\kappa(s)$ in $g$ is at most
$C_2(\mathcal G)\kappa$ by \eqref{lip}. Choose
$0<\kappa<\min\{a_0/2,\xi/(2C_2(\mathcal G))\}$ outside the
finite exceptional set above. To summarize, the three errors in
\eqref{eq:liftbefore} have sum at most
\[
 \frac{2\zeta C_0}{\omega^2}
 +2C_2(\mathcal H)\norm{U-U_0}_\infty
 +C_2(\mathcal G)\kappa
 <\frac{\xi}{4}+\frac{\xi}{4}+\frac{\xi}{2}=\xi .
\]
The family $\mathcal H$ is fixed before choosing $\zeta$ and
$\epsilon_-,\epsilon_+$. These choices determine $\mathcal G$
before we choose $\kappa$. In particular a single path satisfies
\eqref{eq:liftbefore} for all pairs $p_-,p_+$.

On $\widehat E$ we have $g(\widehat t(s))=Xg(U_\kappa(s))X^{-1}$. Using
$\norm{X^{\pm1}-I}<\xi$ and $\norm{D_p(s)}\le1$, we obtain
\begin{align*}
 \norm{g(\widehat t(s))-D_p(s)}
 &\le (1+\xi)^2\xi+\norm{XD_p(s)X^{-1}-D_p(s)}\\
 &\le (1+\xi)^2\xi+\xi(1+\xi)+\xi<5\xi .
\end{align*}
Let $\widetilde g$ be the remainder of $g/(1+5\xi)$ modulo
$z^{\widehat d}$. The polynomial $g$ is divisible by $z^2$, and taking
the remainder preserves this property. Since $\widehat t(s)^{\widehat d}=0$ for
every $s$, we have
$\widetilde g(\widehat t(s))=g(\widehat t(s))/(1+5\xi)$, of norm at most one.
It follows that $\widetilde g\in\JJ_{\widehat F}$ and that
$B=\widetilde g(\widehat t(1))$ satisfies
\[
 \norm{B-D_p(1)}\le
 \frac{5\xi+5\xi\norm{D_p(1)}}{1+5\xi}<10\xi<\delta .
\]
This proves \eqref{lift}.

\smallskip
\noindent\emph{Separation.}
Let $x,y\in \widehat E$ satisfy the hypotheses of part (iii) and write
$x^\flat=X^{-1}x$. Then
\[
 \norm{J_-^*x^\flat}\ge\norm{J_-^*x}-\norm{X^{-1}-I}\norm{x}
 \ge1/4-2\xi>0.
\]
The first nonzero coordinate of $x^\flat$ in the basis $(f_j)$ therefore
lies in the minus block. Let $i$ be its index and $x_i^\flat$ its value.
Write $a_j$ for the entry of $U_\kappa(1)$ at row $j+1$, column $j$.
Strict lower triangularity and $a_j\ne0$ show by induction that
the first nonzero coordinate of $U_\kappa(1)^r x^\flat$ is at $i+r$, with
value $x_i^\flat a_i\cdots a_{i+r-1}$, for $0\le r\le \widehat d-i$.
For $2\le r\le \widehat d-i$ these vectors thus form a triangular basis of
$\operatorname{span}\{f_{i+2},\ldots,f_{\widehat d}\}$. The unused coordinate
between the blocks guarantees that this space contains $J_+E$,
even when $i$ is the last index of the minus block.

In particular there is a polynomial $p$ divisible by $z^2$, of degree
at most $\widehat d-i<\widehat d$, such that $p(U_\kappa(1))X^{-1}x=J_+J_+^*y$.
Since $X$ fixes $J_+E$ pointwise, this gives
\[
 p(\widehat t(1))x=J_+J_+^*y,\qquad
 \ip{p(\widehat t(1))x}{y}=\norm{J_+^*y}^2\ge1/16 .
\]
In particular $\max_s\norm{p(\widehat t(s))}$ is finite and positive.
Dividing $p$ by this number gives a member of $\JJ_{\widehat F}$ with
strictly positive real pairing.

To make the lower bound uniform, consider
$\Phi(x,y)=\max_{B\in\Acal_{\widehat F}}\re\ip{Bx}{y}$.
Compactness of $\Acal_{\widehat F}$ gives the maximum, and $\norm{B}\le1$
gives
\[
 |\Phi(x,y)-\Phi(\widetilde x,\widetilde y)|
 \le 2\norm{x-\widetilde x}+2\norm{y-\widetilde y}
\]
on the admissible set. This set is closed and bounded in
$\widehat E\times \widehat E$, hence compact. The continuous function $\Phi$ is
positive there by the preceding argument, so its minimum $\mu$ is
positive. This lower bound is for the present extension only.
This proves part (iii).
\end{proof}

\section{From finite stages to a contraction}\label{sec:limit}
The initial stage can be chosen freely. We also allow a prescribed
bounded family $\mathcal P$ of matrix $*$-polynomials and a number
$\varepsilon>0$ controlling the first error. These choices will let
us use the same construction in the proof of Theorem~\ref{path}.

\subsection{Two families chosen at each stage}
Suppose we have reached stage $(H_n,u_n,F_n)$, starting at $n=0$.
Write $E_n=H_n\ominus\C u_n$, $d_n=\dim E_n$ and $h_n=d_n+1$.
We denote the endpoint and its restriction to $E_n$ by
\[
 B_n=F_n(1),\qquad N_n=B_n|_{E_n}.
\]
In the decomposition $F_n(s)=\alpha_n(s)P_{u_n}+t_n(s)$
of \eqref{stage}, $t_n(s)$ is nilpotent on $E_n$ and vanishes
on $\C u_n$. Thus $t_n(1)|_{E_n}=N_n$.
The first polynomial family converts separation estimates on
$E_n$ into bounds on the whole path.

For $p\in\JJ_{F_n}$ put
\begin{equation}\label{test}
 q_p(z)=p(z)(1-z^{d_n})^{k_n}.
\end{equation}
We can choose a single integer $k_n\ge1$ such that
$|q_p(x)|\le1$ on $[0,1]$ for every $p\in\JJ_{F_n}$.
Indeed, compactness of the coefficients and divisibility by $z^2$
give a finite $A_n\ge1$ with $|p(x)|\le A_n x^2$ on that interval.
Choose $0<a_n<1$ with $A_na_n^2\le1$. On $[0,a_n]$ the estimate
already holds, and on $[a_n,1]$ it suffices to take
$A_n(1-a_n^{d_n})^{k_n}\le1$.

Since $t_n(s)^{d_n}=0$, the factor $(1-z^{d_n})^{k_n}$
evaluates to the identity on the nilpotent summand. There
$\norm{p(t_n(s))|_{E_n}}\le1$ by the definition of $\JJ_{F_n}$.
On $\C u_n$ the polynomial $q_p$ acts by $q_p(\alpha_n(s))$.
Since $q_p(1)=0$,
\begin{equation}\label{testnorm}
 M_{F_n}(q_p)\le1,\qquad
 q_p(B_n)|_{E_n}=p(N_n),\qquad q_p(B_n)u_n=0 .
\end{equation}
Thus the first family $\KK_n^0=\{q_p:p\in\JJ_{F_n}\}$ is compact
in a finite coefficient space. Set $L_n=C_1(\KK_n^0)$.

The second family will exclude spectrum outside $[0,1]$. Let
\[
 K_n=\{\lambda\in\C:|\lambda|\le1,\
                   \dist(\lambda,[0,1])\ge1/(n+1)\}.
\]
For $\lambda\in K_n$, let $s_\lambda$ be the nearest point of
$[0,1]$ to $\lambda$ and set $v_\lambda=\lambda-s_\lambda$.
For $0\le x\le1$, the right derivative at zero of
$t\mapsto|\lambda-s_\lambda-t(x-s_\lambda)|^2$ is nonnegative.
Thus $\re((x-s_\lambda)\overline{v_\lambda})\le0$.
Choose $R>0$ with $(2R+1)|v_\lambda|^2>1$ and put
$w=s_\lambda-Rv_\lambda$. Then
\[
 \max_{0\le x\le1}|x-w|^2
 \le1+R^2|v_\lambda|^2
 <(R+1)^2|v_\lambda|^2=|\lambda-w|^2.
\]
The ratio $|(x-w)/(\lambda-w)|$ has maximum strictly less than
one on the interval. Since $\lambda\ne0$, the factor
$(x/\lambda)^{d_n}$ is bounded there for this fixed $\lambda$.
We can therefore take $k$ large enough that
\[
 r_\lambda(z)=(z/\lambda)^{d_n}
                  \left((z-w)/(\lambda-w)\right)^k
\]
has modulus at most $1/4$ there. This polynomial is one at
$\lambda$ and annihilates every $t_n(s)|_{E_n}$. Hence
$M_{F_n}(r_\lambda)\le1/4$. The open sets
$\{z:|r_\lambda(z)|>3/4\}$ cover $K_n$. Select a finite subcover
and let $\KK_n^1$ consist of its polynomials.

\subsection{Choice of errors}
Let $b_n>0$ be the smallest entry of $B_n$. For $n\ge1$, let $\mu_n$
be the constant obtained in Proposition~\ref{step}(iii) in passing
from $n-1$ to $n$, and put $\mu_0=1$. After forming the two families
at stage $n$, choose
\begin{equation}\label{budget}
 0<\delta_{n+1}<2^{-n-12}
 \min\big\{1,\varepsilon,\ \min_{0\le j\le n} b_j,\
       \min_{0\le j\le n}\mu_j,\ \min_{0\le j\le n} L_j^{-1}\big\}.
\end{equation}
Apply Proposition~\ref{step} with this tolerance and the family
\[
 \mathcal P\ \cup\ \bigcup_{j=0}^n(\KK_j^0\cup\KK_j^1).
\]
This is a finite union of bounded families. It is immaterial how
large the degree bound becomes at a later stage.
Write $J_{n+1,\pm}$ and $V_{n+1,s}$ for the isometries supplied
by the proposition. The inequalities for the next step involve
$\mu_{n+1}$ and $L_{n+1}$ only after they have been determined.

Identify $H_n$ with its coordinate image and list the old coordinates
first. The dimensions increase strictly by \eqref{recover}.
The completion of the union is therefore $\ell^2$. For later use,
set $\Delta_n=\sum_{k>n}\delta_k$. Each minimum in \eqref{budget}
retains all the earlier bounds. Since
$\sum_{j=n}^{\infty}2^{-j-12}=2^{-n-11}$, we have
\begin{equation}\label{tailbudget}
 \Delta_n<2^{-n-10}\min\{1,\varepsilon,b_n,\mu_n,L_n^{-1}\}.
\end{equation}

\subsection{Convergence on the old coordinates}
Let $I_n:H_n\to\ell^2$ be the inclusion and $P_n=I_n I_n^*$
the orthogonal projection. For $x\in H_n$ and $k>j\ge n$,
iteration of \eqref{incl} gives
\[
 \max\{\norm{B_kx-B_jx},\norm{B_k^*x-B_j^*x}\}
 \le\norm x\sum_{r=j+1}^k\delta_r ,
\]
where we view the finite spaces inside $\ell^2$. Both sequences
therefore have limits on the dense union. They extend by continuity
to contractions on $\ell^2$. Passing to the limit in
$\ip{B_kx}{y}=\ip{x}{B_k^*y}$ for $x,y$ in the union shows that
the limits are adjoints. Denote the first by $T$. We have
\begin{equation}\label{eq:tail}
 \err(T,B_n;I_n)\le\Delta_n .
\end{equation}
The extensions $I_nB_nI_n^*$ converge to $T$ in the strong-star
topology, by density and their common norm bound.

Each pair of coordinates $i,j$ belongs to some $H_n$. The entries
of $T$ are real by pointwise convergence. By
\eqref{eq:tail}, $\ip{Te_j}{e_i}\ge b_n-\Delta_n>0$.

We can now prove $u_n\rightharpoonup0$ independently of cyclicity.
For $x$ in the union we have $x\in H_{n-1}$ for all large $n$, so
\eqref{incl} gives
$|\ip{x}{u_n}|\le\norm{x}\norm{P_{n-1}u_n}\le\delta_n\norm{x}$.
The conclusion follows by density since $\norm{u_n}=1$.
Writing $P_{E_n}$ for the orthogonal projection onto $E_n$ in
$\ell^2$, we obtain
\begin{equation}\label{eq:en}
 P_{E_n}x=P_nx-\ip{x}{u_n}u_n\longrightarrow x
 \qquad(x\in\ell^2).
\end{equation}
The spaces $E_n$ need not be nested.

\subsection{Bounds on the whole limiting space}
For $q\in\mathcal P\cup\KK_n^0\cup\KK_n^1$, iteration of
\eqref{old} gives $M_{F_k}(q)\le M_{F_n}(q)+\sum_{j=n+1}^k\delta_j$
for $k>n$. Evaluation on the zero extension adds a summand of norm
$\norm{q(0)}\le M_{F_k}(q)$ because $F_k(0)=0$. Products of
uniformly bounded strongly convergent sequences converge strongly
to the corresponding product. This follows for two factors by
adding and subtracting the product of the first approximant with the
second limit, and for longer products by induction. Strong-star
convergence therefore yields strong convergence for each fixed
matrix $*$-polynomial, including on its coefficient space tensored
with $\ell^2$. Testing on unit vectors gives
\begin{equation}\label{limit}
 \norm{q(T)}\le M_{F_n}(q)+\Delta_n .
\end{equation}
The error bound is independent of the size of the coefficient
matrices, although we passed to the limit at each size separately. For the family
used to separate vectors we also have
\begin{equation}\label{oldlimit}
 \sup_{p\in\JJ_{F_n}}\norm{q_p(T) I_n-I_n q_p(B_n)}
 \le L_n\Delta_n\longrightarrow0 .
\end{equation}
This follows from \eqref{lip}, \eqref{eq:tail} and \eqref{tailbudget}.
The distinction is important. Estimate \eqref{oldlimit} compares
operators on $H_n$, whereas \eqref{limit} controls their action
on vectors supported outside $H_n$ as well.

For the reverse bound regard $V_{n+1,s}$ as an isometry into
$\ell^2$ by composing it with $I_{n+1}$. Its range is orthogonal
to $H_n$. The triangle inequality in \eqref{eq:tail} and
\eqref{recover} yields
\begin{equation}\label{models}
 \err(T,F_n(s);V_{n+1,s})\le\Delta_{n+1}+\delta_{n+1}=\Delta_n .
\end{equation}
For each $q\in\mathcal P$, \eqref{lip} and the isometry property
give $\norm{q(F_n(s))}\le\norm{q(T)}+C_1(\mathcal P)\Delta_n$.
Taking the maximum over $s$ and using \eqref{limit} gives
\begin{equation}\label{twosided}
 M_{F_n}(q)-C_1(\mathcal P)\Delta_n
 \le\norm{q(T)}\le M_{F_n}(q)+\Delta_n\qquad(q\in\mathcal P).
\end{equation}
In particular these estimates apply at $n=0$, for the path chosen
before the induction.

\section{Cyclicity, the spectrum and the diagonal sums}\label{sec:cyclic}

\subsection{Separation at two different levels}
An estimate at a single level would require the error in projecting
$x,y$ onto $E_n$ to be small compared with $\mu_n$.
The convergence in \eqref{eq:en} gives no such comparison.
As in \cite[\S5]{coupled} and \cite[\S4]{trad}, we fix the level
where we separate vectors and let the level of approximation tend
to infinity. See also \cite[Remark~7.4, p.~38]{badea}. In the present
setting the inclusions of complements are only approximate.
Their errors will be summed before the separation constant is used.

In this section operators on $E_n$ act by zero on its orthogonal
complement in $\ell^2$. We make the analogous convention for the
adjoint of an isometry whose target is a finite subspace.

\begin{lemma}\label{lem:words}
For all unit vectors $x,y\in\ell^2$ there is $n\ge1$ such that
for every $m\ge n$ one can find $p_m\in\JJ_{F_m}$ with
\[
 \re\ip{p_m(N_m)x}{y}\ge\mu_n/2-\Delta_n .
\]
\end{lemma}
\begin{proof}
\emph{Step 1. Distributing the vectors.}
By \eqref{eq:en} we can fix $n\ge1$ so that the normalized
projections $x_0,y_0$ of $x,y$ onto $E_{n-1}$ satisfy
$\norm{x-x_0},\norm{y-y_0}<1/100$. Indeed, normalization of a
nonzero orthogonal projection of a unit vector increases the
approximation error by at most a factor of two. For $j\ge n$ set
\[
 U_j=(J_{j,-}+J_{j,+})/\sqrt2:E_{j-1}\longrightarrow E_j .
\]
Orthogonality of the two ranges makes $U_j$ an isometry. By
\eqref{inclbis}, $\norm{U_j v-v}\le\delta_j\norm v$ for
$v\in E_{j-1}$ in the ambient space. Put $x_*=U_nx_0$ and
$y_*=U_ny_0$. In particular,
\[
 \norm{J_{n,-}^*x_*}=\norm{J_{n,+}^*y_*}=1/\sqrt2 .
\]

Now let $m\ge n$ be arbitrary and set $k=m-n$. For each word
$\sigma=(\sigma_1,\ldots,\sigma_k)$ of signs from $\{-,+\}$ let
\[
 J_\sigma=J_{m,\sigma_k}\cdots J_{n+1,\sigma_1}:E_n\longrightarrow E_m .
\]
For $k=0$ the sole word is empty and its isometry is the identity.
For two distinct words, cancel the common last signs in the
inner product. The first differing pair gives orthogonal ranges.
Expanding the product gives
\[
 U_m\cdots U_n x_0=2^{-k/2}\sum_\sigma J_\sigma x_* .
\]
The distance between consecutive partial products applied to $x_0$
is at most $\delta_j$ at step $j$. Their total change is at most
$\Delta_{n-1}$. As $1/100+\Delta_{n-1}<1/50$, it follows that
\begin{equation}\label{spread}
 \begin{aligned}
 \left\|x-2^{-k/2}\sum_\sigma J_\sigma x_*\right\|&<1/50,\\
 \left\|y-2^{-k/2}\sum_\sigma J_\sigma y_*\right\|&<1/50 .
 \end{aligned}
\end{equation}

\emph{Step 2. Choosing separate polynomials.}
Put $v_\sigma=2^{k/2}J_\sigma^*x$ and
$w_\sigma=2^{k/2}J_\sigma^*y$. Applying $J_\sigma^*$ to the first
difference in \eqref{spread} gives
$2^{-k/2}(v_\sigma-x_*)$. Bessel's inequality for the orthogonal
ranges and the corresponding calculation for $y$ show that
\[
 2^{-k}\sum_\sigma
  \big(\norm{v_\sigma-x_*}^2+\norm{w_\sigma-y_*}^2\big)<2/50^2 .
\]
Call a word good when both distances are at most $1/4$. Each
exceptional word contributes more than $1/16$ to the unweighted
sum. Their fraction is less than $32/50^2<1/2$.
On every good word the two norms are at most $5/4$ and
\[
 \min\{\norm{J_{n,-}^*v_\sigma},\norm{J_{n,+}^*w_\sigma}\}
 \ge 1/\sqrt2-1/4>1/4 .
\]
By Proposition~\ref{step}(iii) choose $A_\sigma\in\Acal_{F_n}$
with $\re\ip{A_\sigma v_\sigma}{w_\sigma}\ge\mu_n$ for each good
word. Take $A_\sigma=0$ on the others. Thus
\begin{equation}\label{words}
 \begin{aligned}
 D_m&=\sum_\sigma J_\sigma A_\sigma J_\sigma^*,\\
 \re\ip{D_mx}{y}
 &=2^{-k}\sum_\sigma\re\ip{A_\sigma v_\sigma}{w_\sigma}
 \ge\mu_n/2 .
 \end{aligned}
\end{equation}

\emph{Step 3. Combining the choices.}
We claim that for \emph{every} assignment
$A_\sigma\in\Acal_{F_n}$ to the words of length $m-n$, the sum
$D_m$ in \eqref{words} is within $\sum_{j=n+1}^m\delta_j$ of some
member of $\Acal_{F_m}$. At length zero
$D_n=A_\varnothing\in\Acal_{F_n}$. At positive length group the
words by their last sign $\nu$. The corresponding operators for
the shorter words give two sums $D_{m-1}^\nu$ on $E_{m-1}$ with
\[
 D_m=\sum_{\nu\in\{-,+\}}J_{m,\nu}D_{m-1}^\nu J_{m,\nu}^*.
\]
By induction on the word length, each sum $D_{m-1}^\nu$ is within
$\sum_{j=n+1}^{m-1}\delta_j$ of a member of $\Acal_{F_{m-1}}$.
The two errors act on orthogonal summands, so the norm of their
sum is the larger of their norms. Applying \eqref{lift} to the
two approximants adds at most $\delta_m$ to the error, regardless
of the number of words. We obtain $p_m\in\JJ_{F_m}$ with
\[
 \norm{p_m(N_m)-D_m}\le\sum_{j=n+1}^m\delta_j\le\Delta_n .
\]
Pairing against $x,y$ in \eqref{words} proves the lemma.
\end{proof}

\subsection{Every nonzero vector is cyclic}
Fix unit vectors $x,y$ and choose $n$ as in Lemma~\ref{lem:words}.
For each $m\ge n$, take a polynomial $p_m$ supplied by the lemma
and define $q_m=q_{p_m}$ by \eqref{test}. By \eqref{testnorm},
$I_m q_m(B_m) I_m^*=p_m(N_m)$ on $\ell^2$. Decompose the difference
as
\[
 q_m(T)x-p_m(N_m)x=
 \big(q_m(T)I_m-I_mq_m(B_m)\big)I_m^*x
   +q_m(T)(I-P_m)x .
\]
The first term has norm at most $L_m\Delta_m$ by \eqref{oldlimit}.
For the second we have $\norm{q_m(T)}\le1+\Delta_m<2$ by
\eqref{testnorm} and \eqref{limit}. Thus
\[
 \re\ip{q_m(T)x}{y}
 \ge \mu_n/2-\Delta_n-L_m\Delta_m-2\norm{(I-P_m)x}.
\]
Keeping $n$ fixed, we have $L_m\Delta_m\to0$ by
\eqref{tailbudget} and $P_mx\to x$. Since $\Delta_n<\mu_n/8$,
\[
 \liminf_{m\to\infty}\re\ip{q_m(T)x}{y}
 \ge\mu_n/2-\Delta_n>0 .
\]
Thus some polynomial in $T$ separates $x$ from $y$. The criterion
in Section~\ref{sec:intro} proves that every nonzero vector is cyclic.

\subsection{The spectrum}
If $r\in\KK_n^1$, then \eqref{limit} gives
$\norm{r(T)}\le1/4+\Delta_n<1/2$. If $\lambda\in\sigma(T)\cap K_n$,
the finite subcover defining $\KK_n^1$ supplies such an $r$ with
$|r(\lambda)|>3/4$. This contradicts polynomial spectral mapping.
Since $T$ is a contraction and the sets $K_n$ cover the part of
the closed unit disc outside $[0,1]$, we get $\sigma(T)\subseteq[0,1]$.

Conversely, fix $\lambda\in[0,1]$. Choose $s_n\in[0,1]$ with
$\alpha_n(s_n)=\lambda$, by continuity and the endpoint values.
The vectors $z_n=V_{n+1,s_n}u_n$ are unit vectors orthogonal to
$H_n$, and \eqref{models} gives
\[
 \max\{\norm{Tz_n-\lambda z_n},\norm{T^*z_n-\lambda z_n}\}
 \le\Delta_n\longrightarrow0 .
\]
Thus $\lambda I-T$ cannot have a bounded inverse. This proves the
reverse inclusion directly from the realization of the path.

An eigenvector of $T$ would span an invariant line. An eigenvector
of $T^*$ would yield an invariant hyperplane by orthogonal
complementation. Cyclicity excludes both. It follows that
$\lambda I-T$ is injective with dense range, since the range has
orthogonal complement $\ker(\bar\lambda I-T^*)$. For
$\lambda\in[0,1]$ it cannot also be surjective by the bounded
inverse theorem. This is precisely membership in the continuous
spectrum.

\subsection{No loss in the diagonal sum}
Extending $N_n$ by zero on $\C u_n$, we have
$B_n=P_{u_n}+N_n$ and $P_{u_n}N_n=N_nP_{u_n}=0$.
Hence $B_n^m=P_{u_n}+N_n^m$ for $m\ge1$. By nilpotence,
$\Tr(B_n^m)=1$. Each diagonal entry of $B_n$ is at least $b_n$.
Consequently
\begin{equation}\label{smalltrace}
 h_n b_n\le1,\qquad h_n\Delta_n\le 2^{-n-10}
\end{equation}
by \eqref{tailbudget}. Strong convergence alone would give a bound
on the diagonal sum with a possible loss at infinity.
To rule out this loss, fix $m\ge1$ and telescope
\[
 T^m I_n-I_n B_n^m
 =\sum_{j=0}^{m-1}T^{m-1-j}(TI_n-I_nB_n)B_n^j .
\]
The right side has norm at most $m\Delta_n$ by contractivity and
\eqref{eq:tail}. Comparing the first $h_n$ diagonal entries with
the finite trace now gives
\[
 \left|\sum_{j=1}^{h_n}\ip{T^me_j}{e_j}-1\right|
 \le m h_n\Delta_n\le m\,2^{-n-10}.
\]
All diagonal entries are nonnegative. The partial sums are therefore
nondecreasing, and a subsequence tends to one. This proves
\eqref{diagidentity}.

\begin{proof}[Conclusion of the proof of Theorem~\ref{main}]
The preceding arguments apply to any initial stage, any bounded
family $\mathcal P$ and any $\varepsilon>0$. For existence alone
take $H_0=\C^2$, $u_0=(1,1)/\sqrt2$, $F_0(s)=sP_{u_0}$,
$\mathcal P=\{0\}$ and $\varepsilon=1$. The nilpotent part on
the one-dimensional complement is zero, as allowed in
Definition~\ref{def:stage}. The construction in Section~\ref{sec:limit}
and the conclusions of this section prove all the assertions.
\end{proof}

\section{Approximation along a prescribed path}\label{sec:models}

\subsection{Preparing the initial stage}
It remains to remove the auxiliary conditions imposed on a stage.
An admissible path may have a noncyclic nilpotent part, zero entries
at the endpoint, or no finite partition into affine pieces. We also
need arbitrarily many initial coordinates on which the endpoint
acts almost as zero.

\begin{lemma}\label{prep}
Let $F(s)$ be an admissible path on $\C^h$. Given $\eta>0$ and
an integer $b\ge2$, there is a stage $(H_0,u_0,F_0)$ on
$H_0=\C^{hb}$ such that
\[
 \max_s\norm{F_0(s)-(F(s)\oplus0)}<\eta ,
\]
where the first $h$ coordinate vectors support the prescribed path.
\end{lemma}
\begin{proof}
By uniform continuity take a piecewise affine interpolant $A$ of
$F$ with uniform error below $\eta/3$, keeping both endpoints.
Convex combinations between successive values preserve the
monotonicity of entries, the common vector $u$ and the common
triangular basis on $u^\perp$.

Use the product space $\C^h\otimes\C^b$ with the coordinates in
$\C^h\otimes\C e_1$ listed first. Choose a strictly positive real
unit vector $w\in\C^b$ with $\norm{P_w-P_{e_1}}<\eta/6$ and put
$u_0=u\otimes w$. For $0<\tau<\min(1,\eta/12)$ set
\[
 B(s)=(1-\tau)A(s)\otimes P_w+\tau sP_{u_0}.
\]
Since $\norm{A(s)}\le1$ by \eqref{schur}, the distance from
$B(s)$ to $A(s)\otimes P_{e_1}$ is less than $\eta/3$. Every
entry of $B$ has slope at least
$\gamma=\tau\min_{i,j}(u_0)_i(u_0)_j>0$. On $u_0^\perp$ the path
is a copy of $(1-\tau)A(s)|_{u^\perp}$ together with a zero block
on $\C^h\otimes w^\perp$. It is strictly lower triangular in a
common real orthonormal basis, also when $h=1$.

Let $V$ be the forward shift in this ordered basis, equal to zero
on $u_0$. Each entry in the coordinate basis has modulus at most
one. Take $0<\kappa<\min(\gamma/2,\eta/3)$ avoiding the finitely
many values for which a first subdiagonal entry of $B(1)+\kappa V$
on the complement is zero. The path $F_0(s)=B(s)+\kappa sV$ starts
at zero and has strictly positive entry slopes. Its action and its
adjoint action on $u_0$ agree and have value $u_0$ at the endpoint.
The three uniform errors add to less than $\eta$, as required.
\end{proof}

\begin{proof}[Proof of Theorem~\ref{path}]
For each integer $k\ge1$ use Lemma~\ref{prep} with $b=k+1$ and
$\eta=1/k$. Denote the resulting initial path by $F_{0,k}$ and
the inclusion of its space into $\ell^2$ by $I_{0,k}$.
Apply the construction with $\varepsilon=1/k$ and
\[
 \mathcal P_k=\{Q:\deg Q\le k,\ \nu(Q)\le1\}
\]
over all matrix sizes and both letters. This is a bounded family
in the sense of Section~\ref{sec:step}. Write $T_k$ for the
resulting operator. It satisfies Theorem~\ref{main}.

Put $B=F(1)\oplus0$ on $\ell^2$. By \eqref{eq:tail} and
Lemma~\ref{prep}, both $(T_k-B)I_{0,k}$ and
$(T_k^*-B^*)I_{0,k}$ have norm less than $2/k$. The initial space
at step $k$ contains the first $h(k+1)$ coordinates. Thus both differences
tend to zero on every finitely supported vector. The uniform norm
bound gives strong-star convergence by density.

Fix $D\ge0$ and take $k\ge\max(1,D)$. For $\deg Q\le D$,
$\nu(Q)\le1$, the estimate \eqref{lip} has constant at most $1+D$
when used for the singleton $\{Q\}$ at radius one.
For the lower bound in \eqref{twosided} we can therefore apply
\eqref{lip} to $Q$ alone in \eqref{models}, replacing
$C_1(\mathcal P_k)$ by $1+D$. Using $1+k$ here would lose the
convergence for fixed $D$. Since $\Delta_0<1/k$, we obtain
\[
 \left|\norm{Q(T_k)}-M_{F_{0,k}}(Q)\right|
 \le (1+D)/k .
\]
Also $M_{F\oplus0}(Q)=M_F(Q)$ since the extra summand gives only
$\norm{Q(0)}$ and $F(0)=0$. Applying \eqref{lip} pointwise on
the two finite paths in Lemma~\ref{prep} yields
\[
 |M_{F_{0,k}}(Q)-M_F(Q)|\le (1+D)/k .
\]
We have thus obtained the explicit estimate
\[
 \sup_{\substack{\deg Q\le D\\ \nu(Q)\le1}}
 \left|\,\norm{Q(T_k)}-M_F(Q)\,\right|
 \le \frac{2(1+D)}{k}\qquad(k\ge\max\{1,D\}).
\]
This proves \eqref{control} with the same sequence for all $D$.
\end{proof}

\smallskip
\noindent\emph{The role of positivity in Theorem~\ref{path}.}
For comparison, write $F(s)=\alpha(s)\oplus N(s)$ on
$\C u\oplus u^\perp$. By Skoufranis \cite[Lemma~2.1]{skou} there are
positive semidefinite matrices $A_k$ of norm one and nilpotent
matrices $M_k$ with $\norm{A_k-M_k}\to0$. For $G_k=\{j/k:0\le j\le k\}$,
take the infinite amplification $Z_k$ of
$\bigoplus_{s\in G_k}(\alpha(s)A_k\oplus N(s))\oplus0_k$, where
$0_k$ is a zero block of size $k$. Since $1$ is an eigenvalue of
$A_k$, each grid value $F(s)$ occurs as a reducing summand. All
remaining scalar values lie in $\alpha([0,1])=[0,1]$, so
$\max_{s\in G_k}\norm{Q(F(s))}\le\norm{Q(Z_k)}\le M_F(Q)$.
Uniform continuity and \eqref{lip} give \eqref{control}. Placing
$F(1)$ first in its original basis and $0_k$ next gives strong-star
convergence by density. Replacing $A_k$ by $M_k$ gives an infinite
amplification of a nilpotent matrix within $o(1)$ of $Z_k$. By
Badea \cite[Theorem~A(a)]{badeaq} this amplification is within $1/k$
of a quasinilpotent operator $Y_k$ with no nontrivial closed
invariant subspace. Dividing $Y_k$ by $\max(1,\norm{Y_k})$ at most
doubles its distance to $Z_k$, so both limits persist by \eqref{lip}.
The cycle argument excludes coordinate positivity for these
contractions. The proof of Theorem~\ref{path} is independent of
this comparison.

\subsection{A finite trace test}
To prove Corollary~\ref{endpoints} we first extract the information
about the non-Perron eigenvalues contained in the trace inequalities.
We use the power-sum method of Cassels \cite{cassels},
as presented in \cite[Ch.~5, Theorem~6]{montgomery}. Here we need
a strictly positive power sum for a nonnilpotent matrix $D$ of size
$d$. We compare coefficients up to order $2d$ in the power-series
identity for $\det(I-zD)$. The coefficients beyond degree $d$
must vanish.

\begin{lemma}\label{powertest}
Let $D$ be a real $d$ by $d$ matrix, $d\ge1$. If
$\Tr(D^m)\le0$ for $1\le m\le2d$, then $D^d=0$.
\end{lemma}
\begin{proof}
Write $p(z)=\det(I-zD)$ and $a_j=-\Tr(D^j)/j$ for $j\ge1$.
Factoring the determinant over $\C$ and expanding the logarithm
near zero gives
\[
 p(z)=\exp\left(\sum_{j\ge1}a_jz^j\right).
\]
Indeed, each eigenvalue $\lambda$, counted with algebraic multiplicity,
contributes $-\lambda^j/j$ to the coefficient of $z^j$ in $\log p(z)$.
The coefficients of $p$ through degree $2d$ depend only on
$a_1,\ldots,a_{2d}$, which are all nonnegative.

If $a_j>0$ for some $j\le d$, take $k=\lfloor d/j\rfloor+1$.
Then $d<kj\le d+j\le2d$. In the expansion of the exponential the
coefficient of $z^{kj}$ is at least $a_j^k/k!>0$. This contradicts
$\deg p\le d$. Thus $a_1=\cdots=a_d=0$, and $p(z)=1$ since it has
degree at most $d$. The characteristic polynomial of $D$ is $z^d$,
so Cayley--Hamilton gives $D^d=0$.
\end{proof}

\begin{proof}[Proof of Corollary~\ref{endpoints}]
Assume (i) and put $C_n=J_h^*T_nJ_h$. Contractivity passes to
the limit. For $m\ge1$ the expansion of $(C_n^m)_{jj}$ includes
exactly the walks contributing to $\ip{T_n^m e_j}{e_j}$ whose
vertices all belong to the first $h$ coordinates. The entries are
nonnegative, so \eqref{diagidentity} gives
\begin{equation}\label{cornerineq}
 \Tr(C_n^m)\le\sum_{j=1}^h\ip{T_n^m e_j}{e_j}\le1 .
\end{equation}
Taking the finite-dimensional limit yields $\Tr(B^m)\le1$ for every
$m\ge1$. This implies (ii).

Assume (ii). Irreducibility and $r(B)=1$ give a real unit Perron
vector $u$ with strictly positive coordinates and $Bu=u$.
Since $\norm{B^*u}\le1$ and $\ip{B^*u}{u}=1$, equality in
Cauchy--Schwarz gives $B^*u=u$. Thus $B=1\oplus D$ on
$\C u\oplus u^\perp$. In a real orthonormal basis of $u^\perp$
the matrix $D$ is real of size $d=h-1$. By (ii),
\[
 \Tr(D^m)=\Tr(B^m)-1\le0\qquad(1\le m\le2d).
\]
Lemma~\ref{powertest} gives $D^d=0$, proving (iii).

If (iii) holds, then $B$ commutes with $P_u$ and hence leaves both
$\C u$ and $u^\perp$ invariant. The scalar on $\C u$ is nonnegative
and its $(h-1)$st power is one, so $Bu=B^*u=u$.
The restriction to $u^\perp$ is nilpotent. Choose a real orthonormal
basis adapted to the increasing kernels of its powers and reverse
the order. In that basis all $sB|_{u^\perp}$ are strictly lower
triangular. Thus $s\mapsto sB$ is admissible, and Theorem~\ref{path}
gives (iv). Finally, strong convergence on the first $h$ basis
vectors implies norm convergence of the compressions, giving (i).

\smallskip
\noindent\emph{Sharpness.}
Fix $h\ge2$. Let $u=h^{-1/2}(1,\ldots,1)$ and $d=h-1$. In a real orthonormal
basis $v_1,\ldots,v_d$ of $u^\perp$ define $R$ by
\[
 Ru=0,\qquad Rv_i=v_{i+1}\ (1\le i<d),\qquad Rv_d=-v_1.
\]
For $0<\epsilon<1/(h-1)$ set $B=P_u+\epsilon R$. Since $R$
vanishes on $\C u$ and maps into $u^\perp$,
\[
 |\ip{Re_j}{e_i}|\le\norm{(I-P_u)e_j}\,\norm{(I-P_u)e_i}=1-1/h .
\]
Thus each entry of $B$ is at least $1/h-\epsilon(1-1/h)>0$. On $\C u$ it is the identity and on
$u^\perp$ it is $\epsilon$ times an orthogonal matrix. In particular
$\norm B=r(B)=1$. For $m\ge1$ we have $B^m=P_u+\epsilon^m R^m$.
On $u^\perp$, $R^d=-I$ and $R^m$ has zero diagonal in the chosen
basis whenever $d$ does not divide $m$. It follows that
\[
 \Tr(B^m)=
 \begin{cases}
  1,&1\le m<2d,\ m\ne d,\\
  1-d\epsilon^d,&m=d,\\
  1+d\epsilon^{2d},&m=2d .
 \end{cases}
\]
All tests through $2d-1$ hold, but \eqref{cornerineq} precludes
approximation because the next test fails.
\end{proof}

For instance, when $h=2$ and $\epsilon=1/2$ the same construction
gives the matrix
\[
 B=\begin{pmatrix}1/4&3/4\\3/4&1/4\end{pmatrix}.
\]
It has $\Tr B=1/2$ and
$\Tr(B^2)=5/4$. Already in dimension two the first trace alone
cannot decide the question.

\subsection{Different limits at a common endpoint}\label{sec:profiles}
We return to the paths $F_t$ introduced after Theorem~\ref{path}.
They all end at the same rank-one projection. The norm limits in
Corollary~\ref{profiles} depend on $t$.

Let $u=(1,1,1)/\sqrt3$, choose real orthonormal vectors $a,b$
spanning $u^\perp$ and set $Nx=\ip{x}{a}b$. For $0\le t\le1$ define
\[
 F_t(s)=sP_u+\frac{t}{3}\min(s,1-s)N,\qquad 0\le s\le1.
\]
The two slopes $P_u\pm tN/3$ are entrywise nonnegative since every
entry of $P_u$ is $1/3$ and every entry of $N$ has modulus at most
one. Both $F_t(s)$ and $F_t(s)^*$ act on $u$ by $s$. On $u^\perp$
the ordered basis $a,b$ makes all the restrictions strictly lower
triangular. Thus each path is admissible, with endpoint $P_u$.

\begin{corollary}\label{profiles}
For each $t\in[0,1]$ there is a sequence $(T_{k,t})_{k\ge1}$ in
$\TT$ with strong-star limit $P_u\oplus0$ such that, writing
$A_{k,t}=T_{k,t}-T_{k,t}^*$, we have
\begin{equation}\label{skewlimit}
 \lim_{k\to\infty}\norm{A_{k,t}}=\frac{t}{6},\qquad
 \norm{R A_{k,t}R}=\norm{A_{k,t}}\quad(k\ge1)
\end{equation}
for every orthogonal projection $R$ with finite-dimensional kernel.
In particular $R$ may delete any finite set of coordinates, and
the set may depend on $k$.

For the same sequence and every fixed integer $m\ge1$,
\begin{align}
 \lim_{k\to\infty}\sum_{j>3}\ip{T_{k,t}^m e_j}{e_j}&=0,
 \label{diagtail}\\
 \lim_{k\to\infty}\norm{(I-T_{k,t})^m}
 &=\frac{\sqrt{4+(mt/6)^2}+mt/6}{2}.
 \label{powerprofile}
\end{align}
\end{corollary}
\begin{proof}
Fix $t$ and take the sequence constructed in the proof of
Theorem~\ref{path} for $F_t$. For every nonzero matrix
$*$-polynomial $Q$, applying \eqref{control} to $Q/\nu(Q)$ gives
$\norm{Q(T_{k,t})}\to M_{F_t}(Q)$. Write
$c=(t/3)\min(s,1-s)$. Since $(N-N^*)a=b$, $(N-N^*)b=-a$ and $(N-N^*)u=0$,
we have $\norm{N-N^*}=1$.
Hence $\norm{F_t(s)-F_t(s)^*}=c$, with maximum $t/6$.
Taking $Q=z-z^*$ gives the limit in \eqref{skewlimit}.

For the exact equality we use Proposition~\ref{essential} below,
which follows directly from the estimates in
Section~\ref{sec:limit}. It applies to each $T_{k,t}$ chosen above.
For $A=A_{k,t}$ the difference $A-RAR=(I-R)A+RA(I-R)$ has finite
rank. Hence the distance of $A$ to the compact operators satisfies
\[
 \norm A=\inf_{K\ \text{compact}}\norm{A+K}
          \le\norm{RAR}\le\norm A .
\]

For each fixed $m\ge1$, strong convergence and contractivity give
$T_{k,t}^m\to(P_u\oplus0)^m=P_u\oplus0$ strongly. Applying
\eqref{diagidentity} before taking the limit gives
\[
 \sum_{j>3}\ip{T_{k,t}^m e_j}{e_j}
 =1-\sum_{j=1}^3\ip{T_{k,t}^m e_j}{e_j}
 \longrightarrow 1-\sum_{j=1}^3|\ip{e_j}{u}|^2=0 .
\]
This proves \eqref{diagtail} without interchanging an infinite sum
and a strong limit.

Finally, take $Q(z)=(1-z)^m$. On $\C u$ the operator $(I-F_t(s))^m$
acts by $(1-s)^m$. On $u^\perp$ it equals $I-mcN$ because $N^2=0$.
In the basis $a,b$ the matrix of $I-xN$ for $x\ge0$ is
$\left(\begin{smallmatrix}1&0\\-x&1\end{smallmatrix}\right)$.
Its squared singular values are the roots of
$\lambda^2-(2+x^2)\lambda+1=0$, so its norm is
$(\sqrt{4+x^2}+x)/2$. This expression is increasing in $x$ and
at least one. It therefore dominates the contribution from $\C u$
and has maximum at $s=1/2$, where $x=mc=mt/6$. This proves
\eqref{powerprofile}.
\end{proof}

\section{Analytic polynomials and the role of degree}\label{sec:degree}

For an analytic matrix polynomial $Q$ set
$\norm{Q}_{[0,1]}=\max_{0\le s\le1}\norm{Q(s)}$. If $A$ is
self-adjoint with spectrum $[0,1]$, then the spectral theorem gives
$\norm{Q(A)}=\norm{Q}_{[0,1]}$. We will approach this equality on
all polynomials of a prescribed degree, uniformly in the matrix size.
For general $*$-polynomials such a relative bound is impossible
in $\TT$. Indeed, $z-z^*$ vanishes on the real interval and would
force self-adjointness. This explains the use of $\nu$ in
Theorem~\ref{path}.

\subsection{A logarithmic change of variable}
We first record a lower bound. For every $T\in\TT$ and every
analytic matrix polynomial $Q$,
\begin{equation}\label{lowpoly}
 \norm{Q}_{[0,1]}\le\norm{Q(T)}.
\end{equation}
In fact, let $v,w\in\C^r$ be unit vectors and
$p(z)=\ip{Q(z)v}{w}$. For $V_vx=v\otimes x$ and $V_wx=w\otimes x$,
we have $p(T)=V_w^*Q(T)V_v$. For $s\in[0,1]$, spectral mapping
gives $|p(s)|\le\norm{p(T)}\le\norm{Q(T)}$. Take the supremum over
$v,w$ and $s$.

\begin{corollary}\label{degree}
Given $D\ge1$ and $\varepsilon>0$, there is an $S\in\TT$ such that
\begin{equation}\label{degreebound}
 \norm{Q}_{[0,1]}\le\norm{Q(S)}
 \le (1+\varepsilon)\norm{Q}_{[0,1]}
\end{equation}
for all analytic matrix polynomials $Q$ of degree at most $D$ and
all matrix sizes.
\end{corollary}
\begin{proof}
We give a direct construction from any $T\in\TT$, which exists by
Theorem~\ref{main}. For $L>0$ put $r=1-e^{-L}$ and use the principal
logarithm to define
\[
 f_L(z)=-L^{-1}\log(1-rz)
       =\sum_{j\ge1}\frac{r^j}{jL}z^j,\qquad S_L=f_L(T).
\]
The series has radius $1/r>1$. Its coefficients are positive and
sum to one, so $S_L$ is a contraction with strictly positive entries.
Since $f_L$ increases from zero to one on $[0,1]$, spectral mapping
gives $\sigma(S_L)=[0,1]$. Every closed $T$-invariant subspace is
$S_L$-invariant by norm convergence. Conversely, the norm-convergent exponential
series recovers $T$ from $S_L$, since
\[
 T=\frac{I-\exp(-LS_L)}{r}.
\]
Thus $\Lat(S_L)=\Lat(T)$. As in Section~\ref{sec:cyclic}, neither
$S_L$ nor $S_L^*$ has an eigenvector, and the spectrum is continuous.

For each $m\ge1$ the power series $f_L(z)^m=\sum_{j\ge m} b_j z^j$
has nonnegative coefficients summing to one. By Tonelli's theorem,
\[
 \sum_{i\ge1}\ip{S_L^m e_i}{e_i}
 =\sum_{j\ge m} b_j\sum_{i\ge1}\ip{T^j e_i}{e_i}
 =1 .
\]
This proves $S_L\in\TT$.

We estimate the distance from $f_L(z)$ to the real interval. On
$|z|\le1$ we have $e^{-L}\le|1-rz|\le2$ and $\re(1-rz)>0$.
Consequently
\[
 -\frac{\log 2}{L}\le\re f_L(z)\le1,\qquad
 |\operatorname{Im}f_L(z)|\le\frac{\pi}{2L}.
\]
The distance to the interval therefore satisfies
\[
 \dist(f_L(z),[0,1])\le\frac{\sqrt{(\log 2)^2+\pi^2/4}}{L}<\frac2L .
\]
The classical Markov inequality on $[-1,1]$ bounds the supremum
norm of the derivative of a polynomial of degree at most $D$ by
$D^2$ times that of the polynomial \cite[\S1]{totik}.
For a complex polynomial $p$ and a fixed real point $s$, choose
$|\zeta|=1$ with $\zeta p'(s)=|p'(s)|$ and apply the real inequality
to $\re(\zeta p)$ at $s$. Rescale to $[0,1]$ and take
$p(s)=\ip{Q(s)v}{w}$ for unit vectors $v,w$. Taking their supremum
and iterating gives
\[
 \norm{Q^{(j)}}_{[0,1]}\le(2D^2)^j\norm Q_{[0,1]}
 \qquad(0\le j\le D).
\]
Expand $Q$ at a point of $[0,1]$ nearest to $f_L(z)$. Taylor's
formula yields
\[
 \norm{Q(f_L(z))}
 \le \sum_{j=0}^D\frac{(4D^2/L)^j}{j!}\norm Q_{[0,1]}
 \le e^{4D^2/L}\norm Q_{[0,1]} .
\]
Apply \eqref{vn} to the Taylor polynomials of $Q\circ f_L$ at zero.
Their series converges uniformly on the closed unit disc and in
norm at $T$, since the radius is greater than one. Hence
\[
 \norm{Q(S_L)}\le e^{4D^2/L}\norm Q_{[0,1]} .
\]
Together with \eqref{lowpoly} this proves \eqref{degreebound} for
$S=S_L$ whenever $L\ge4D^2/\log(1+\varepsilon)$.
\end{proof}

The operators $S_L$ converge to zero in the strong-star topology.
Indeed, for $a_j=r^j/(jL)$ the sequence $(a_j)_{j\ge1}$ decreases
to zero. Therefore
\[
 \norm{S_L(I-T)}
 \le a_1+\sum_{j\ge2}(a_{j-1}-a_j)=2r/L .
\]
The range of $I-T$ is dense and $\norm{S_L}\le1$. The same argument
for the adjoints applies on the dense range of $I-T^*$.
Theorem~\ref{path} allows a prescribed nonzero endpoint.
For the path $F(s)=sP_u$ one has $M_F(Q)=\norm{Q}_{[0,1]}$ for
analytic $Q$. At fixed degree, Markov's inequality as used above
gives $\nu(Q)\le e^{2D^2}\norm{Q}_{[0,1]}$ by Taylor expansion at
zero. Thus \eqref{control} also yields \eqref{degreebound} along a
sequence with nonzero strong-star limit $P_u\oplus0$.

\subsection{Growth for a fixed operator}
For fixed $T\in\TT$ let $K_D(T)$ be the supremum of $\norm{q(T)}$
over scalar analytic polynomials of degree at most $D$ with
$\norm{q}_{[0,1]}\le1$. Let $\widehat K_D(T)$ be the corresponding
supremum over analytic matrix polynomials of all sizes.
Both constants are nondecreasing in $D$ and at least one.

\begin{proposition}\label{growth}
For every $T\in\TT$,
\[
 \lim_{D\to\infty}\widehat K_D(T)^{1/D}=1,\qquad
 \sum_{D\ge1}\frac{\log K_D(T)}{D^2}=\infty .
\]
In particular $K_D(T)\to\infty$.
\end{proposition}
\begin{proof}
Fix $\rho>1$. The map $z(w)=(2+w+w^{-1})/4$ sends the unit circle
onto $[0,1]$ and $|w|=\rho$ onto an ellipse $\Gamma_\rho$ enclosing
this interval. Let $\deg Q\le D$ and $\norm Q_{[0,1]}\le1$.
The function $w^{-D}Q(z(w))$ is analytic outside the closed unit
disc, including at infinity. It is continuous up to the unit circle
and has norm at most one there. The maximum principle applied to
its matrix coefficients between arbitrary unit vectors gives
$\max_{\Gamma_\rho}\norm{Q(z)}\le\rho^D$. Cauchy's formula gives
\[
 Q(T)=\frac{1}{2\pi i}\int_{\Gamma_\rho}
 Q(z)\otimes(zI-T)^{-1}\,dz ,
\]
where the ellipse is positively oriented. It follows that
\[
 1\le\widehat K_D(T)\le
 \frac{\operatorname{length}(\Gamma_\rho)}{2\pi}
 \max_{z\in\Gamma_\rho}\norm{(zI-T)^{-1}}\,\rho^D.
\]
The prefactor is independent of the matrix size and of $D$. Taking
$D$th roots and then letting $\rho\downarrow1$ proves the limit.

For the second assertion we use Wermer's theorem \cite{wermer}
(see also \cite[\S6, pp.~51--52]{atzmon} for a stronger form).
If $U$ is
invertible, its spectrum contains more than one point, and
\begin{equation}\label{wermercond}
 \sum_{n\in\mathbb Z}\frac{\log\norm{U^n}}{1+n^2}<\infty ,
\end{equation}
then $U$ has a nonzero proper closed invariant subspace.

Take $U=\exp(iT)$. Its spectrum is the arc
$\{e^{is}:0\le s\le1\}$, so every integer power of $U$ has spectral
radius one. The terms in \eqref{wermercond} are nonnegative.
For $n\ge1$ truncate $\exp(\pm inz)$ at degree $4n$. For $|z|\le1$
and also at $T$, the norm of the discarded tail is at most
\[
 \sum_{j>4n}\frac{n^j}{j!}
 \le \frac43\,\frac{n^{4n+1}}{(4n+1)!}
 \le \frac43(e/4)^{4n+1}<1 .
\]
Here successive terms have ratio less than $1/4$, and
$j!\ge(j/e)^j$. On the real interval the exponential has modulus
one, so the truncation has supremum norm at most two. Consequently
\[
 \norm{U^{\pm n}}\le2K_{4n}(T)+1\le3K_{4n}(T).
\]
If the series in the proposition converged, its subseries at $D=4n$
would give \eqref{wermercond}, since $1/(1+n^2)\le16/(4n)^2$.
The resulting invariant subspace of $U$ would be invariant for
$T$ as well. Indeed, $r(I-U)=2\sin(1/2)<1$, so the principal
logarithm gives $T=-i\log U=i\sum_{j\ge1}(I-U)^j/j$ in operator
norm. Here $\log(e^{iz})=iz$ in a neighborhood of $[0,1]$.
This contradicts $T\in\TT$.
Finally the divergence forces the nondecreasing constants $K_D(T)$
to tend to infinity.
\end{proof}

\section{Further properties of the operators}\label{sec:consequences}
Throughout this section $T$ is an operator obtained in
Section~\ref{sec:limit}. By the classical theorems of Aronszajn
and Smith \cite{aronszajn} and Lomonosov \cite{lomonosov},
$T$ is noncompact and commutes with no nonzero compact operator.
Its spectrum meets the unit circle only at $1$, so the criterion
of Brown, Chevreau and Pearcy \cite[Corollary~1.2, p.~31]{bcp}
for contractions whose spectrum contains the circle does not apply.
We first examine how closely $T$ can nevertheless be approximated
by a direct sum of finite matrices.

\subsection{Approximation by blocks in the coordinate basis}
Write $[A,B]=AB-BA$. An operator $T$ is \emph{quasidiagonal} if
$\norm{[T,P_n]}\to0$ for some increasing finite-rank orthogonal
projections $P_n$ converging strongly to $I$ \cite[p.~902]{halmos}. We use
the initial coordinate projections of Section~\ref{sec:limit}. The
trace class $\sone$ consists of compact operators whose singular
values have finite sum, denoted by $\norm{\cdot}_{\sone}$.

\begin{proposition}\label{traceapprox}
Let $T$ be an operator obtained in Section~\ref{sec:limit}, and let
$P_n$ be the projections onto its successive coordinate spaces $H_n$.
Then $\sum_{n\ge0}\norm{[T,P_n]}_{\sone}<\infty$.
For every $\eta>0$ there is an orthogonal sum $D$ of compressions
of $T$ to finite intervals of coordinates such that
\[
  T-D\in\sone,\qquad \norm{T-D}_{\sone}<\eta .
\]
All entries within each block of $D$ are strictly positive, and
$T-D$ is entrywise nonnegative.
\end{proposition}
\begin{proof}
Since $(I-P_n)I_n=0$, the two estimates in \eqref{eq:tail} imply
\[
 \max\{\norm{(I-P_n)TP_n},\norm{P_nT(I-P_n)}\}\le\Delta_n .
\]
Both operators have rank at most $h_n$. Their difference is $[T,P_n]$,
so \eqref{smalltrace} yields
$\norm{[T,P_n]}_{\sone}\le 2 h_n\Delta_n\le2^{-n-9}$.

With $R_n=P_{n+1}-P_n$, take the orthogonal block sum
\[
 D_N=P_NTP_N+\sum_{n\ge N}R_nTR_n .
\]
Its partial sums converge strongly, since the blocks are contractions
on mutually orthogonal spaces. Expand $P_{n+1}TP_{n+1}-P_nTP_n$
using $P_{n+1}=P_n+R_n$ and sum from $N$ to $k$. As $k\to\infty$
the strong limit gives
\[
 T-D_N=\sum_{n\ge N}(R_nTP_n+P_nTR_n).
\]
Each term has trace norm at most $2h_n\Delta_n$. The series thus
converges in trace norm and its norm tends to zero as $N$ tends to
infinity. The sign assertions follow because forming $D_N$ retains
the entries within a block and sets all other entries to zero.
\end{proof}

\subsection{Essential norms}
Let $C^*(I,T)$ be the norm closure of the scalar $*$-polynomials
in $T$, including constants. For an operator $A$ on $\ell^2$ its
essential norm is $\norm A_{\rm ess}=\inf_K\norm{A+K}$, with the
infimum over compact operators $K$. Badea \cite[Theorem~A(c)]{badeaq}
obtained equality of norm and essential norm on the corresponding
algebras for quasinilpotent examples. Here \eqref{models} gives
the requisite copies on successive intervals of coordinates.

\begin{proposition}\label{essential}
Let $T$ be an operator obtained in Section~\ref{sec:limit}.
For every $A\in C^*(I,T)$ we have $\norm A_{\rm ess}=\norm A$.
In particular this algebra contains no nonzero compact operator.
\end{proposition}
\begin{proof}
Set $W_n=V_{n+1,1} I_n^*$, with $V_{n+1,1}$ viewed as a map
into $\ell^2$. Then $W_n^*W_n=P_n$ and the range of $W_n$ lies
in $H_{n+1}\ominus H_n$. In particular $\norm{W_n}=1$. Writing
$V=V_{n+1,1}$ temporarily, we have
\[
 [T,W_n]=(TV-VB_n)I_n^*+V(B_n I_n^*-I_n^*T).
\]
By \eqref{models} and the adjoint estimate in \eqref{eq:tail}
this commutator has norm at most $2\Delta_n$. The same bound
holds for $[T^*,W_n]$. The product rule for commutators gives
$\norm{[A,W_n]}\to0$ for every scalar $*$-polynomial in $T$,
and then for every $A\in C^*(I,T)$ by norm approximation.

For compact $K$, $\norm{KW_n}\le\norm{K(I-P_n)}\to0$ by finite-rank
approximation and strong convergence of $P_n$. Testing on fixed unit
vectors gives $\norm{W_n A}=\norm{P_n A}\to\norm A$. Hence
\[
 \norm A=\lim_n\norm{W_n A}=\lim_n\norm{(A+K)W_n}\le\norm{A+K}.
\]
Take the infimum over $K$. For compact $A$, take $K=-A$.
\end{proof}

This is the result used for $T_{k,t}-T_{k,t}^*$ in the proof
of Corollary~\ref{profiles}.

\subsection{Diagonal sums and a positive semigroup}
Theorem~\ref{main} gives a sequence of probability distributions
on $\N$ with masses $\ip{T^me_j}{e_j}$ at $j$. Their mass on every
finite set tends to zero. Indeed, the Katznelson--Tzafriri theorem
\cite{kt} gives $\norm{T^m(I-T)}\to0$ because $T$ is a contraction
and $\sigma(T)$ meets the unit circle only at one. The range of
$I-T$ is dense. Approximation on this range and $\norm{T^m}\le1$
imply $T^mx\to0$ for every $x$. The same argument applies to $T^*$.

For the sequence in Corollary~\ref{profiles}, this shows why $m$
must be fixed in \eqref{diagtail}. Fix $t$ and write
$a_{k,m}=\sum_{j>3}\ip{T_{k,t}^m e_j}{e_j}$. For fixed $k$, the
first three diagonal entries tend to zero as $m\to\infty$, while the
sum over all coordinates is one. Together with \eqref{diagtail}
this gives
\[
 \lim_{m\to\infty}\lim_{k\to\infty}a_{k,m}=0,\qquad
 \lim_{k\to\infty}\lim_{m\to\infty}a_{k,m}=1 .
\]

For $f(z)=\sum_{m\ge1}a_m z^m$ with $\sum_m |a_m|<\infty$,
define $f(T)$ by the norm-convergent series. By positivity and
\eqref{diagidentity},
\[
 \sum_{m\ge1}|a_m|\sum_{j\ge1}\ip{T^m e_j}{e_j}
 =\sum_{m\ge1}|a_m|<\infty .
\]
We may therefore sum in either order to obtain
\begin{equation}\label{diagonalfunction}
 \sum_{j\ge1}\ip{f(T)e_j}{e_j}=f(1).
\end{equation}

\begin{corollary}\label{semigroup}
There is a norm-continuous semigroup $(S(t))_{t\ge0}$ of
contractions on $\ell^2$ such that for every $t>0$, $S(t)$ has
strictly positive entries and
\[
 \sigma(S(t))=[e^{-t},1],\qquad \norm{S(t)}=1,\qquad
 \Lat(S(t))=\{\{0\},\ell^2\}.
\]
Moreover $S(t)x\to0$ for every $x$ as $t\to\infty$, and
\[
 \sum_{j\ge1}\ip{(S(t)-e^{-t}I)e_j}{e_j}=1-e^{-t}.
\]
\end{corollary}
\begin{proof}
Take $S(t)=\exp(t(T-I))$. Its bounded generator gives norm
continuity, $S(0)=I$ and $S(t+s)=S(t)S(s)$. In the expansion
\[
 S(t)=e^{-t}\sum_{m\ge0}\frac{t^m}{m!}T^m
\]
the scalar coefficients are nonnegative and sum to one. This gives
contractivity, and the term with $m=1$ gives strict positivity
for $t>0$. Spectral mapping gives the stated interval, hence also
the norm. For fixed $x$ we have $T^mx\to0$. The coefficients of
every fixed finite initial segment tend to zero as $t\to\infty$.
Bounding the remaining sum by $\sup_{m\ge M}\norm{T^m x}$ and then
letting $M\to\infty$ proves strong stability.

Fix $t>0$. We have $r(I-S(t))=1-e^{-t}<1$, so the spectral radius
formula gives norm convergence of the series in
\[
 T=I+t^{-1}\log S(t)
   =I-\frac1t\sum_{k\ge1}\frac{(I-S(t))^k}{k}.
\]
Indeed, the principal logarithm satisfies
$\log(e^{t(z-1)})=t(z-1)$ in a neighborhood of $[0,1]$, and
its series at one converges on a neighborhood of $\sigma(S(t))$.
The holomorphic functional calculus gives both identities.
Thus every closed subspace invariant for this single $S(t)$ is
invariant for $T$. The last formula of the corollary follows from
\eqref{diagonalfunction} with $f(z)=e^{t(z-1)}-e^{-t}$.
\end{proof}

\begingroup
\small
\section*{AI use declaration}
The authors used OpenAI's ChatGPT to develop mathematical
arguments, draft proofs, search the literature and revise the
exposition. In the proof of Proposition~\ref{step}, it helped
synchronize logarithmic averages (Lemma~\ref{ramps}), control
polynomials involving adjoints (Lemma~\ref{lem:path-transfer}),
and use a killed Markov chain to obtain two copies while preserving
the coordinate inclusion (Sections~\ref{sec:markov}--\ref{sec:copies}).
It also helped recover the path at the new endpoint
(Lemma~\ref{realization}) and adapt the companion matrices to lift
two polynomials with uniform bounds (Section~\ref{sec:couple}).

For Theorem~\ref{main}, it contributed to the choice of summable
errors, the separation of vectors at two levels and the preservation
of diagonal sums (Sections~\ref{sec:limit}--\ref{sec:cyclic}).
In Section~\ref{sec:models} it helped prepare the initial path for
Theorem~\ref{path}, compare the construction with quasinilpotent
approximants, derive the trace test and its sharpness example,
and obtain the norm and compression formulas of
Corollary~\ref{profiles}. It contributed to the logarithmic change
of variable and the use of Wermer's theorem in
Section~\ref{sec:degree}, and to the block approximation, the
essential norm argument and the semigroup construction in
Section~\ref{sec:consequences}. The authors take full responsibility
for the content of the paper, including the correctness of the
arguments and the integrity and accuracy of the citations.

\smallskip
\noindent\textit{Competing interests.} The authors declare no competing interests.

\smallskip
\noindent\textit{Data availability.} No datasets were generated or analyzed in this study.
\endgroup

\end{document}